\documentclass[11pt]{article}
\usepackage[T1]{fontenc}
\usepackage{lmodern,microtype}
\usepackage[letterpaper,margin=1in]{geometry}
\usepackage{amsmath,amssymb,amsthm,bm}
\usepackage{cite,enumitem,booktabs,array,needspace}
\usepackage{tikz}
\usetikzlibrary{arrows.meta,shapes.geometric,calc,backgrounds,fit}
\usepackage{caption}
\usepackage{authblk}
\usepackage[colorlinks=true,linkcolor=blue,citecolor=blue,urlcolor=blue]{hyperref}
\setlist{nosep}

\newcommand{\eps}{\varepsilon}
\renewcommand{\epsilon}{\varepsilon}
\DeclareMathOperator{\mad}{mad}
\DeclareMathOperator{\diam}{diam}

\newcommand{\C}{\mathcal C}
\def\a{\alpha}
\def\b{\beta}
\newcommand{\vph}{\varphi}
\newcommand{\Emph}[1]{\emph{#1}}
\renewcommand\le\leqslant
\renewcommand\ge\geqslant
\newtheorem{lem}{Lemma}

\newtheorem{cor}[lem]{Corollary}
\newtheorem{mainthm}{Main Theorem}
\newtheorem{thmA}{Theorem}

\newtheorem{conjA}[thmA]{Conjecture}
\theoremstyle{definition}

\tikzset{
  every picture/.style={line width=.65pt, line cap=round},
  vertex/.style={circle,draw,fill=white,minimum size=5.5pt,inner sep=0pt},
  three/.style={regular polygon,regular polygon sides=3,draw,fill=white,
    minimum size=11pt,inner sep=0pt},
  four/.style={rectangle,draw,fill=white,minimum size=7pt,inner sep=0pt},
  weak/.style={three,fill=black},
  veryweak/.style={four,fill=black},
  boundary/.style={circle,draw,fill=gray!50,minimum size=5.5pt,inner sep=0pt},
  state/.style={circle,draw,fill=white,minimum size=18pt,inner sep=1pt},
  msg/.style={-{Stealth[length=4pt,width=3.5pt]},shorten >=2pt,shorten <=2pt},
  stub/.style={draw=gray!75},
  region/.style={draw=gray!65,dashed,rounded corners=3pt,fill=gray!5},
  panel/.style={font=\small,anchor=north},
  lab/.style={font=\footnotesize,inner sep=2pt}
}

\title{List-recoloring of Graphs with Small Maximum Average Degree}
\author{Daniel W. Cranston, Xuzhong Wang, Gexin Yu}
\affil[]{\emph{Department of Mathematics, William \& Mary, Williamsburg, VA, USA.}}
\begin{document}

\maketitle

\begin{abstract}
Let $G$ be a graph, and let $L$ be a list-assignment for $G$. The \emph{reconfiguration graph} $\mathcal{C}_L(G)$ 
has as its vertices the proper $L$-colorings of $G$, with edges joining $L$-colorings that differ on 1 vertex.  Cambie, Cames van Batenburg, and the first author conjectured that if $d=\mad(G)$ and $k\ge 
\lceil d+2\rceil$, then for each $k$-assignment $L$ we have $\diam~\C_L(G) = O_d(|G|)$.  This conjecture is easy to verify when $d\le 2$.  We prove the conjecture when $d\in (2,3)\cup (3,3.75)$, strengthening results of the first author, who handled the case $d\in (3,3.4)$.
	Specifically, for each $\epsilon >0$, we prove that if $\mad(G)<3-\epsilon$ and $L$ is a 5-assignment for $G$, then $\diam~\C_L(G)=O_{\epsilon}(|G|)$.  Similarly, if $\mad(G)<3.75-\epsilon$ and $L$ is a 6-assignment for $G$, then $\diam~\C_L(G)=O_{\epsilon}(|G|)$.
	The key new tool in our proofs is a 
{\hyperref[lem:general-extension]{\textcolor{black}{Generalized Extension Lemma}}}, 
which allows us to consider reducible configurations of arbitrary size.  Our proofs use this flexibility in discharging arguments that are fundamentally \emph{global}, rather than local.
\end{abstract}

\section{Introduction}

The field of \emph{reconfiguration} studies the global connectivity of the solution space of various problems.
For example, given 2 solutions to an instance $\Pi$ of 3-SAT, we might ask whether we can transform one to 
the 
other through a sequence of steps that each flip the truth value of 1 variable.  We also require
that after each step our resulting variable assignment is again a solution to $\Pi$.  We model
this solution space as a graph with a node for each solution to $\Pi$, and an edge between each pair of 
solutions that differ on only 1 variable.  So our original question ``Can we transform one solution to the
other?'' can be rephrased as ``Do the nodes corresponding to the solutions lie in the same component of
this 3-SAT reconfiguration graph?''  Other natural questions include ``Can we transform every solution into
every other?'' (Is the reconfiguration graph connected?) and if so ``What is the longest this might take?''
(What is the reconfiguration graph's diameter?)
This reconfiguration paradigm has been applied to a wide range of topics such as independent sets, dominating
sets, spanning trees, perfect matchings, hamiltonian cycles, triangulations, and~graph~colorings.

Here we study reconfiguration of graph colorings.  In fact, we work in a more general setting.  For a graph
$G$, with vertex set $V(G)$ and edge set $E(G)$, a \emph{list-assignment} $L$ gives to each vertex $v$ a
list (set) of allowable colors $L(v)$.  A \emph{$k$-assignment} is a list-assignment $L$ such that $|L(v)|=k$
for all $v\in V(G)$.  And an \emph{$L$-coloring} $\vph$ is a proper coloring ($\vph(v)\ne \vph(w)$ for each
edge $vw$) such that $\vph(v)\in L(v)$ for all $v$.  The \emph{$L$-reconfiguration graph} $\C_L(G)$ has as
its nodes the $L$-colorings of $G$ with 2 $L$-colorings adjacent when they differ on exactly 1 vertex.
In the case that $L(v)=\{1,\ldots,k\}$ for all $v$, we denote $\C_L(G)$ by $\C_k(G)$.

The problem of assigning radio frequencies in a wireless network is often modeled by graph coloring.  But 
because different devices may have different available spectra, it is natural instead to use list-coloring.
And if we need to reassign these frequencies, then we use list-coloring reconfiguration; for short, we call
it \emph{list-recoloring}.

The problems of recoloring and list-recoloring have been widely studied~\cite{BBFHMP,BB18,quadratic-lower-bound,BH-poly-cereceda's,BP,CCvBC,cranston-sparse,cranston10planar,DF2,DF1,feghali-mad,feghali-JCTB,FJP-Brooks}, particularly in sparse graphs.
Recall that, for a nonnegative integer $d$, a graph $G$ is \emph{$d$-degenerate} if its vertices can be ordered as $v_1,\ldots,v_n$ such
that each $v_i$ has at most $d$ neighbors with larger indices. Equivalently, every nonempty subgraph $H$ contains a
vertex $v$ with $d_H(v)\le d$. The \emph{maximum average degree of $G$}, denoted $\mad(G)$, is
\[
 \mad(G):=\max_{H\subseteq G,\ |V(H)|\ge1}\frac{2|E(H)|}{|V(H)|}.
\]
Thus, $\mad(G)$ is the largest average degree over all nonempty subgraphs of $G$.
For each positive integer $d$, if $\mad(G)<d$, then $G$ is $(d-1)$-degenerate.
And if $G$ is $d$-degenerate, then $\mad(G)<2d$. So these 2 notions are equivalent, up to a factor of $2$.

Cereceda conjectured~\cite[Conjecture~5.21]{cereceda-diss} that if $G$
is $d$-degenerate and $k\ge d+2$, then $\C_k(G)$ is connected and has
diameter $O(|G|^2)$. Bartier et al.~\cite{BBFHMP} conjectured that if
also $k\ge d+3$, then $\C_k(G)$ has diameter $O(|G|)$. Both problems
remain open whenever $d\ge2$. We focus on the following related problem,
due to Cambie, Cames van Batenburg, and Cranston~\cite[\S 8]{CCvBC}.

\begin{conjA}[Mad Coloring Reconfiguration Conjecture~\cite{CCvBC}]
	\label{mad-recoloring-conj}
	For each $n$-vertex graph $G$, if $\mad(G)=d$ and $L$ is a $k$-assignment for $G$ such that
	$k\ge \lceil d+2\rceil$, then $\diam~\C_{L}(G) = O_d(n)$.
\end{conjA}

The strongest general results in this direction are due to Bousquet and
Perarnau~\cite{BP}; Feghali~\cite{feghali-mad} later gave a simpler
proof. Both proofs are phrased for coloring but also work for
list-coloring.

\begin{thmA}[\!\!\cite{BP,feghali-mad}]%
	\label{BP-thm}%
	For all $\epsilon>0$ and $d>0$, there is a constant $c=c(d,\epsilon)$
	such that the following holds. If $G$ is an $n$-vertex graph with
	$\mad(G)=d$ and $L$ is a $k$-assignment for $G$ with
	$k\ge \lceil d+1+\epsilon\rceil$, then $\diam~\C_L(G) = O(n^c)$.
\end{thmA}

For what values of $d$ is the Mad Coloring Reconfiguration Conjecture known?
If $d<1$, then $G$ is edgeless, so the conjecture holds trivially.
If $d=1$, then $G$ is a matching, so again the conjecture holds easily.
And the case $d\in(1,2]$ reduces\footnote{
Fix a $4$-assignment $L$ for $G$ and $L$-colorings $\a$ and $\b$.
We recolor $G$ from $\a$ to $\b$ with each vertex recolored at most $3$ times.
If $G$ has a vertex $v$ with $d(v)\le1$, then the result holds by induction on $G-v$,
and we extend to $G$ by the Extension Lemma below, since $\lceil3/2\rceil+1=3$.
Otherwise $\delta(G)\ge2$ and $\mad(G)\le2$, so every component is a cycle.
On each cycle, process its vertices in an arbitrary order. Before giving $v$ its target color $\b(v)$,
recolor each neighbor currently using $\b(v)$ to a color not currently used on its closed neighborhood.
There is such a color, since each list has size $4$ and each closed neighborhood has size $3$.
No vertex already given its target color needs to move again, by properness of $\b$.
Each vertex is recolored at most once for each of its 2 neighbors, and once to its own target color.
} to the case that $G$ is a cycle.
In this paper we prove Conjecture~\ref{mad-recoloring-conj} in the cases
(i) that $d\in(2,3)$ and (ii) that $d\in(3,3.75)$.
We also note that the case $d\in(3,3.4)$ was proved previously~\cite[Theorem~2]{cranston-sparse} by the first author.

\begin{mainthm}\label{thm:five}\label{thm: 5-list}
For each $\epsilon>0$ there is a constant $k(\epsilon)$ such that the
following holds. If $\mad(G)<3-\epsilon$, $L$ is a $5$-assignment for
$G$, and $\alpha,\beta$ are $L$-colorings, then some recoloring sequence
from $\alpha$ to $\beta$ recolors each vertex at most $k(\epsilon)$
times.
\end{mainthm}

\begin{mainthm}\label{thm:six}\label{thm: 6-list}
For each $\epsilon>0$ there is a constant $k(\epsilon)$ such that the
following holds. If $\mad(G)<3.75-\epsilon$, $L$ is a $6$-assignment for
$G$, and $\alpha,\beta$ are $L$-colorings, then some recoloring sequence
from $\alpha$ to $\beta$ recolors each vertex at most $k(\epsilon)$
times.
\end{mainthm}

Such a sequence has at most $k(\epsilon)|V(G)|$ steps, so in both cases we have
\[
 \diam~\C_L(G)=O_\epsilon(|V(G)|).
\]

A \emph{configuration} is a subgraph $H$ together with specified upper bounds on the degrees in $G$ of its vertices.
Often proofs of coloring results use the notion of reducible configurations. A proof assumes that $G$ is a
minimal counterexample to a claimed theorem, and deduces that $G$ cannot contain a certain configuration.
However, we sometimes prefer to prove this reducibility independent of specific details of the theorem.
This motivates our next few definitions.

Fix a positive integer $k$ and $t\in\{5,6\}$.
A recoloring sequence $\sigma$ is \Emph{$k$-good} if $\sigma$ recolors each vertex at most $k$ times.
For each vertex $v$, let \Emph{$s_\sigma(v)$} denote the number of steps of $\sigma$ that recolor $v$.
For a set $X\subseteq V(G)$, let $\a_{G-X}$ denote the restriction of a coloring $\a$ to $G-X$.
We use the same notation when deleting a subgraph, in which case we delete its vertex set.

Fix a nonempty set $X\subseteq V(G)$, a $t$-assignment $L$ for $G$, 2 $L$-colorings $\a$ and $\b$,
and a $k$-good recoloring sequence $\sigma'$ from $\a_{G-X}$ to $\b_{G-X}$.
Now $\sigma'$ is \emph{$k$-extendible} to $X$ if there exists a $k$-good recoloring sequence
$\sigma$ from $\a$ to $\b$ that restricts to $\sigma'$ on $G-X$.
The set subgraph (configuration) $G[X]$ is \Emph{$k$-reducible} if every such choice of $L,\a,\b,\sigma'$ 
is $k$-extendible to $X$.  A subgraph is $k$-reducible if its vertex set is; a configuration is $k$-reducible 
if this holds whenever it occurs.
Whenever we use reducibility, we specify the list size $t$ for the argument.

In each proof we fix $k$ and choose a counterexample $G,L,\a,\b$ with the fewest vertices.
Then $G$ contains no $k$-reducible set $X$. Indeed, the maximum average degree does not increase when we delete $X$,
so minimality gives a $k$-good recoloring sequence from $\a_{G-X}$ to $\b_{G-X}$.
Since $X$ is $k$-reducible, the sequence extends to a $k$-good sequence from $\a$ to $\b$, a contradiction.

Our notation and terminology are mostly standard. However, we highlight a few terms.
A \emph{$d$-vertex} is a vertex of degree $d$; a \emph{$d^+$-vertex} has degree at least $d$,
and a \emph{$d^-$-vertex} has degree at most $d$.
Similarly, a \emph{$d$-neighbor} is a neighbor of degree $d$, and \emph{$d^+$-neighbors} and \emph{$d^-$-neighbors} are defined analogously.
We write $N(v)$ for the open neighborhood of $v$, and let $N[v]:=N(v)\cup\{v\}$, for its closed neighborhood.
All graphs are finite and simple.

Section~\ref{sec:extension} proves our extension lemmas.
In Section~\ref{sec:five}, we prove Main Theorem~\ref{thm:five}
by restoring short paths in suitable orders and then applying discharging.
Section~\ref{sec:six} proves Main Theorem~\ref{thm:six}.
There we first prove a general reducibility condition for connected subgraphs of bounded radius.
We then use discharging to find a set satisfying this condition.

\section{Extension Lemma and its Generalization}\label{sec:extension}

Recall that $s_\sigma(v)$ counts the recolorings of $v$ in a sequence $\sigma$, and that $\sigma$ is \emph{$k$-good} if $s_\sigma(v)\le k$ for every vertex $v$.
We first recall the Extension Lemma~\cite{BBFHMP,cranston-sparse}.

\begin{lem}[Extension Lemma]\label{lem:single-extension}
Let $L$ be a list-assignment for a graph $G$, let $\alpha$ and $\beta$ be
$L$-colorings of $G$, and fix $v\in V(G)$. Let
$q:=|L(v)|-d_G(v)-1$, and suppose $q\ge1$. If a recoloring sequence $\sigma'$ from
$\alpha_{G-v}$ to $\beta_{G-v}$ recolors neighbors of $v$ a total of $m$ times,
then $\sigma'$ extends to a sequence from $\alpha$ to $\beta$ that recolors $v$ at most $\lceil m/q\rceil+1$ times.
\end{lem}
\begin{proof}
Call each step of $\sigma'$ that recolors a neighbor of $v$ an \emph{event} of $v$, and call the color assigned by that event its \emph{incoming color}.
Start with $\alpha$ and execute $\sigma'$ in order.
Immediately before an event whose incoming color is the current color of $v$, we recolor $v$ as follows.
Exclude the current colors of $v$ and its neighbors, leaving at least $q$ colors in $L(v)$.
Choose one that also avoids the incoming colors of the next $q-1$ events, or all remaining events if fewer remain.
Execute the pending event.

Number the events $1,\ldots,m$. If consecutive recolorings of $v$ occur before events $i$ and $j$, then $j\ge i+q$ by our choice of color at event $i$.
Thus, if $v$ is recolored $n$ times during $\sigma'$, then the last of those recolorings occurs 
no earlier than event $1+(n-1)q$.
When $n>0$, this gives $n\le\lfloor(m-1)/q\rfloor+1=\lceil m/q\rceil$.
The bound also holds when $n=0$.
After $\sigma'$, every neighbor of $v$ has its color in $\beta$, so we finish by giving $v$ color $\beta(v)$ if needed.
\end{proof}

In the $5$-list setting, we will restore deleted vertices one at a time using the 
{\hyperref[lem:single-extension]{\textcolor{black}{Extension Lemma}}}. 
For some configurations in the $6$-list setting, we instead restore a connected subgraph all at once.
The additional flexibility comes from allowing a vertex to use the current color of a neighbor, after first recoloring that neighbor.
We say that the neighbor \emph{yields} to the vertex.
Cranston~\cite{cranston-sparse} used this technique to prove that a $3$-vertex with at least 2 $3$-neighbors, and a $4$-vertex with 4 $3$-neighbors, are $k$-reducible for $6$-lists whenever $k\ge12$.

The benefit of yielding is that the vertex has 1 more color to choose from, and so can avoid the incoming color of 1 more future event.
The cost is a possible recoloring of the neighbor.
In the next lemma, we choose a rooted spanning tree of the deleted subgraph and allow each vertex to ask its parent to yield.
The parameter $p_v$ limits how often $v$ may use this assistance, and $y_v$ bounds how often $v$ may yield to its children.

\begin{lem}[Generalized Extension Lemma]\label{lem:general-extension}\label{gen-ext-lem}
Let $L$ be a list-assignment for a graph $G$, let $H$ be a nonempty connected induced subgraph of $G$, and let $G':=G-V(H)$.
Root a spanning tree of $H$ at $r$, and write $\mathrm{Ch}(v)$ for the set of children of $v$.
For each $v\in V(H)$, let $c_v:=|L(v)|-d_G(v)-1$, and suppose $c_v\ge1$.
Fix $L$-colorings $\alpha$ and $\beta$ of $G$ and a recoloring sequence $\sigma'$ from $\alpha_{G'}$ to $\beta_{G'}$.

For each $v\in V(H)$, let $m_v$ be a nonnegative integer bounding the number of steps of $\sigma'$ that recolor a neighbor of $v$.
Choose nonnegative integers $p_v$, with $p_r=0$, such that $(c_v+1)p_v\le m_v$.
Let $y_v:=\sum_{u\in\mathrm{Ch}(v)}p_u$.
Under these hypotheses, $\sigma'$ extends to a recoloring sequence $\sigma$ from $\alpha$ to a proper coloring $\gamma$ with $\gamma_{G'}=\beta_{G'}$, such that
\begin{equation}\label{eq:interruption-bound}
 s_\sigma(v)\le\lceil(m_v-p_v+y_v)/c_v\rceil+y_v
 \qquad\text{for every }v\in V(H).
\end{equation}
The restriction of $\sigma$ to $G'$ is exactly $\sigma'$.
The final recolorings to obtain $\beta$ on $H$ are counted separately.
\end{lem}

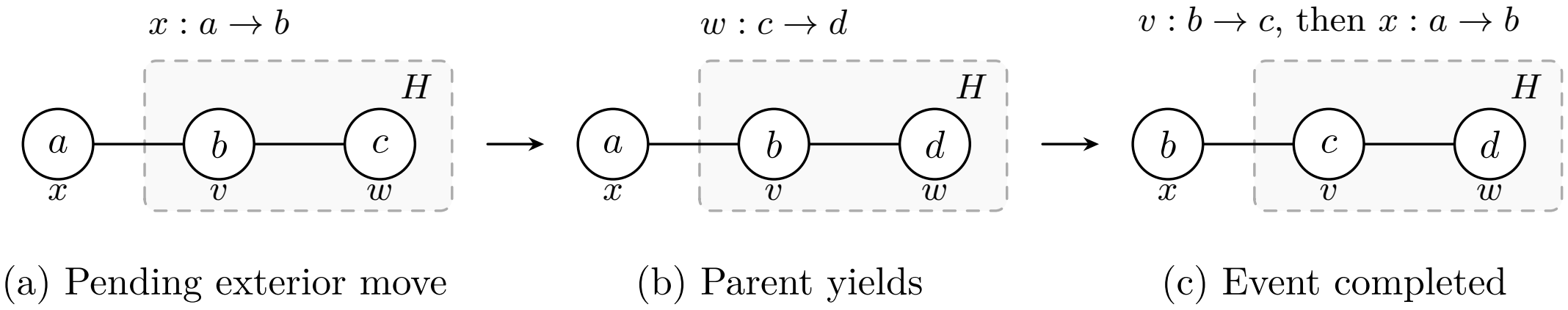
\begin{figure}[tbp]
\centering
\begin{tikzpicture}[x=1cm,y=1cm,font=\small]
\foreach \shift/\ca/\cv/\cp/\tag in
  {0/a/b/c/{(a) Pending exterior move},5/a/b/d/{(b) Parent yields},10/b/c/d/{(c) Event completed}} {
  \begin{scope}[xshift=\shift cm]
    \draw[region] (.78,-.60) rectangle (3.55,.75);
    \node[lab] at (3.23,.52) {$H$};
    \draw (0,0)--(1.45,0)--(2.9,0);
    \node[state] (x\shift) at (0,0) {$\ca$};
    \node[state] (v\shift) at (1.45,0) {$\cv$};
    \node[state] (p\shift) at (2.9,0) {$\cp$};
    \node[lab,below=8pt] at (x\shift) {$x$};
    \node[lab,below=8pt] at (v\shift) {$v$};
    \node[lab,below=8pt] at (p\shift) {$w$};
    \node[panel] at (1.5,-.95) {\tag};
  \end{scope}
}
\draw[msg] (3.8,0)--(4.45,0);
\draw[msg] (8.8,0)--(9.45,0);
\node[lab] at (1.45,1.1) {$x:a\to b$};
\node[lab] at (6.45,1.1) {$w:c\to d$};
\node[lab] at (11.45,1.1) {$v:b\to c$, then $x:a\to b$};
\end{tikzpicture}
\caption{A yielding step in Lemma~\ref{gen-ext-lem}, where $w$ is the parent of $v$. The pending exterior
move is blocked by $v$. If $v$ chooses its parent's color $c$, then the parent
first moves to an available color $d$, after which $v$ and then $x$ move.
The labels inside the circles are colors. Other neighbors are omitted;
their colors are included in the exclusions in the proof.}
\label{fig:yielding}
\end{figure}

\begin{proof}
For each $v\in V(H)$, define events and incoming colors as in the proof of the 
{\hyperref[lem:single-extension]{\textcolor{black}{Extension Lemma}}}, 
 using the steps of $\sigma'$ that recolor neighbors of $v$.
Number these events in order.
Whenever fewer future events remain than a specified number, we use all remaining events.

Start with $\alpha$ and execute $\sigma'$ in order.
Before executing a step $x:a\to b$, recolor each neighbor of $x$ in $H$ that currently has color $b$.
We call these recolorings \emph{regular moves}.
The first $p_v$ regular moves of $v$ are \emph{assisted}, and all later regular moves are \emph{ordinary}.
An assisted move may require the parent of $v$ to yield first.
The 3 types of recoloring moves are specified below.

\begin{enumerate}[label=(\arabic*),leftmargin=*]
\item \emph{Ordinary move.}
Suppose the pending step is event $i$ of $v$.
At least $c_v$ colors in $L(v)$ are absent from $N_G[v]$.
Choose such a color that also avoids the incoming colors of events $i+1,\ldots,i+c_v-1$, and recolor $v$.

\item \emph{Assisted move.}
Again suppose the pending step is event $i$ of $v$.
Let $w$ be the parent of $v$, which exists since $p_r=0$.
Exclude the current color of $v$ and all colors on $N_G(v)\setminus\{w\}$, leaving at least $c_v+1$ colors in $L(v)$.
Choose a remaining color $c$ that also avoids the incoming colors of events $i+1,\ldots,i+c_v$.
If $w$ has color $c$, then make $w$ yield as in (3) before giving $v$ color $c$.
Otherwise, give $v$ color $c$ immediately.

\item \emph{Yield to a child.}
Suppose a child $u$ of $v$ chooses the current color of $v$ in (2), while $x:a\to b$ is pending.
Let $j$ count the events of $v$ already executed, plus the pending event if $x$ is a neighbor of $v$.
At least $c_v$ colors in $L(v)$ are absent from $N_G[v]$.
Choose such a color that also avoids the incoming colors of events $j+1,\ldots,j+c_v-1$, and recolor $v$ before recoloring $u$.
\end{enumerate}

Every recoloring preserves properness.
In particular, the child in (2) takes its chosen color only after its parent has freed up that color.
Moreover, none of these recolorings uses color $b$.
A regular move avoids $b$ because $b$ is the current color of the vertex being recolored.
A yield avoids $b$ because the child requesting the yield still has color $b$.
Thus each neighbor of $x$ with color $b$ makes 1 regular move, possibly preceded by 1 yield of its parent, and we can then execute $x:a\to b$.
Continuing through $\sigma'$ gives the required coloring $\gamma$.
Figure~\ref{fig:yielding} illustrates an assisted move that requires a yield.

We now count the recolorings of a fixed vertex $v$.
Let $m:=m_v$, $p:=p_v$, and $y:=y_v$.
Let $n$ be the number of regular moves of $v$.
Each child $u$ makes at most $p_u$ assisted moves, so the total number of times that $v$ yields is at most $\sum_{u\in\mathrm{Ch}(v)}p_u=y$.

Suppose consecutive regular moves of $v$ occur at events $i$ and $j$.
If $v$ does not yield between these moves, then the choice of color at event $i$ gives $j-i\ge c_v$, or $j-i\ge c_v+1$ if the move at $i$ is assisted.
Suppose instead that $v$ yields between its regular moves at events $i$ and $j$.
Consider the last such yield, and let $c$ be the color $v$ takes.
Let $h$ count the events of $v$ already executed, counting also the pending step if it is an event of $v$.
Thus $h\ge i$, since event $i$ has either been executed or is still pending.

Since this is the last yield, $v$ keeps color $c$ until its regular move at event $j$, so the incoming color of event $j$ must be $c$.
If event $h$ is still pending, then write it as $x:a\to b$.
The child requesting the yield must free up color $b$ before $x$ can take $b$.
Since the child still has color $b$ when $v$ yields, $v$ must choose $c\ne b$.
Thus in either case $j>h$.
By (3), $c$ also differs from the incoming colors of events $h+1,\ldots,h+c_v-1$.
Hence $j\ge h+c_v\ge i+c_v$.
Thus every gap between consecutive regular moves has length at least $c_v$.
An assisted move gives a gap of length at least $c_v+1$ unless $v$ yields during that gap.

We claim that $n\le\lceil(m-p+y)/c_v\rceil$.
Recall that $p(c_v+1)\le m$, by hypothesis.
So if $n\le p$, then $n\le p\le(m-p)/c_v$, as desired.
Now suppose instead that $n>p$, and let $i_1<\cdots<i_n$ be the event indices of the regular moves of $v$.
Each of the $n-1$ gaps $i_{t+1}-i_t$ has length at least $c_v$.
Each of the first $p$ gaps begins with an assisted move and thus has length at least $c_v+1$ unless $v$ yields during that gap.
Since $v$ yields at most $y$ times, at least $p-y$ of these gaps have length at least $c_v+1$.
Summing the gap lengths and using $1\le i_1\le i_n\le m$, we get
\[
 c_v(n-1)+p-y\le i_n-i_1\le m-1.
\]
Thus $n-1<(m-p+y)/c_v$, which proves the claim.
Counting the $n$ regular moves and at most $y$ yields gives $s_\sigma(v)\le n+y\le\lceil(m-p+y)/c_v\rceil+y$.
\end{proof}

The \hyperref[lem:general-extension]{\textcolor{black}{Generalized Extension Lemma}} preserves the prescribed sequence outside $H$, but does not prescribe the final colors on $H$.
The next lemma supplies those colors.

\begin{lem}\label{lem:target-correction}
Let $H$ be an induced subgraph of a graph $G$, and let $L$ be a $6$-assignment for $G$.
Suppose that every vertex of $H$ is a $4^-$-vertex in $G$.
If $L$-colorings $\gamma$ and $\beta$ of $G$ agree outside $H$, then there is a recoloring sequence from $\gamma$ to $\beta$ that recolors only vertices of $H$.
Each $v\in V(H)$ is recolored at most $d_H(v)+1$ times.
\end{lem}
\begin{proof}
Fix an ordering $v_1,\ldots,v_\ell$ of $V(H)$.
Process the vertices in this order, keeping each vertex fixed after assigning its color in $\beta$.
When processing $v_i$, do nothing if $v_i$ already has color $\beta(v_i)$.
Otherwise, first recolor each neighbor $w$ of $v_i$ that currently has color $\beta(v_i)$.
Every such $w$ lies in $H$, since the coloring outside $H$ agrees with $\beta$ and $\beta$ is proper.
Likewise, $w$ is not among the previously fixed vertices $v_1,\ldots,v_{i-1}$.
Since $d_G(w)\le4$, at most 5 colors occur on $N_G[w]$.
Choose a color in $L(w)$ absent from $N_G[w]$, and give $w$ that color.
After recoloring these neighbors, give $v_i$ color $\beta(v_i)$.

All recolorings preserve properness, and no previously fixed vertex is recolored.
Each vertex $v$ is recolored at most once when processing each neighbor in $H$, and at most once when processing $v$ itself.
Thus $v$ is recolored at most $d_H(v)+1$ times.
\end{proof}

We next combine the preceding 2 lemmas to restore a connected subgraph while recoloring each of its vertices at most $k-30$ times. In Section~\ref{sec:six}, we use this bound on an exterior neighbor when restoring an attachment.

\begin{lem}[Extension with a uniform margin]\label{lem:margin}
Let $L$ be a $6$-assignment for a graph $G$, and let $H$ be a nonempty connected induced subgraph of $G$ with a specified vertex $r$.
For each $v\in V(H)$, let $e_v:=d_G(v)-d_H(v)$, the number of neighbors of $v$ outside $H$ ($e_v$ is for ``exterior'').
Suppose every vertex of $H$ is a $4^-$-vertex in $G$, that $e_v\le5-d_G(v)$ for every $v\in V(H)$, and that $e_r<5-d_G(r)$.
Fix $L$-colorings $\alpha$ and $\beta$ of $G$ and a positive integer $k$.
Every $k$-good recoloring sequence from $\alpha_{G-V(H)}$ to $\beta_{G-V(H)}$ extends to a sequence from $\alpha$ to $\beta$ that recolors each vertex of $H$ at most $k-30$ times if either of the following holds.
\begin{enumerate}[label=\textup{(\alph*)}]
\item\label{lem:margin-radius} Let $h$ be a nonnegative integer such that every vertex of $H$ is within distance $h$ of $r$ in $H$. Let $k_0(h):=1000\cdot4^h$, and suppose $k\ge k_0(h)$.
\item\label{lem:margin-tree} Choose a spanning tree of $H$ rooted at $r$ and let $\mathrm{Ch}(v)$ denote the set of children of $v$. From the leaves upward, let
\[
 y_v:=\sum_{u\in\mathrm{Ch}(v)}p_u,
 \qquad
 p_v:=
 \begin{cases}
  64,& d_G(v)=3\text{ and }e_v=2,\\
  2y_v+34,& d_G(v)=4\text{ and }e_v=1,\\
  0,&\text{otherwise}.
 \end{cases}
\]
Let $p:=\max_{v\in V(H)}p_v$, and suppose $k\ge6p+175$.
\end{enumerate}
\end{lem}

\begin{proof}
We use (a) throughout the rest of the paper. We prove the more precise bound in (b) first, then deduce (a) from (b) using a breadth-first spanning tree.
Fix a $k$-good sequence $\sigma'$ from $\alpha_{G-V(H)}$ to $\beta_{G-V(H)}$.
Let $c_v:=5-d_G(v)$. At each ordinary move, $v$ has at least $c_v$ choices for its new color. Since $\sigma'$ is $k$-good, each of the $e_v$ exterior neighbors of $v$ is recolored at most $k$ times, so $v$ has at most $ke_v$ exterior events.
By (b), $p_v>0$ only if $e_v=5-d_G(v)$. Since $e_r<5-d_G(r)$, we have $p_r=0$. For each $v$ with $p_v>0$, we have $c_v\in\{1,2\}$ and $e_v\ge1$, so $(c_v+1)p_v\le3p\le k\le ke_v$.
Thus we can apply the \hyperref[lem:general-extension]{\textcolor{black}{Generalized Extension Lemma}} with $m_v=ke_v$ and then Lemma~\ref{lem:target-correction} to obtain a sequence $\sigma$ from $\alpha$ to $\beta$.
For each $v\in V(H)$,
\begin{equation}\label{eq:margin-count}
 s_\sigma(v)\le\lceil(ke_v-p_v+y_v)/c_v\rceil+y_v+d_H(v)+1.
\end{equation}

Fix $v\in V(H)$, and first suppose that $p_v>0$. If $d_G(v)=3$, then $e_v=2$ and $d_H(v)=1$. Since $v\ne r$, the unique neighbor of $v$ in $H$ is its parent in the spanning tree. Thus $v$ has no children and $y_v=0$. Now $c_v = 2$, so the bound in \eqref{eq:margin-count} is $\lceil(2k-64)/2\rceil+2=k-30$.
If $d_G(v)=4$, then $e_v=1$ and $d_H(v)=d_G(v)-e_v = 3$. Thus $c_v =1$, so \eqref{eq:margin-count} gives $s_\sigma(v)\le k-p_v+2y_v+4=k-30$, since $p_v=2y_v+34$.

Now suppose instead that $p_v=0$. If $e_v=0$, then the \hyperref[lem:general-extension]{\textcolor{black}{Generalized Extension Lemma}} recolors $v$ only when $v$ yields to a child. Thus, $s_\sigma(v)\le y_v+d_H(v)+1\le4p+5\le k-30$.

So assume instead that $p_v=0$ and $e_v>0$. We will again use \eqref{eq:margin-count} to show that $s_\sigma(v)\le k-30$. Since $p_v=0$, it suffices to show that
$$
ke_v+y_v\le c_v\bigl(k-y_v-d_H(v)-31\bigr).
$$
Recall that $k\ge6p+175$. If $v$ is a $4$-vertex with an exterior neighbor, then $p_v>0$, contradicting the present case. Thus $d_G(v)\in\{1,2,3\}$. If $v$ is a $3$-vertex, then $e_v=1=c_v-1$, since $e_v=2$ would give $p_v>0$. If $d_G(v)\le2$, then $e_v\le2\le c_v-1$.

Recall that $y_v\le d_H(v)p$, since $v$ has at most $d_H(v)$ children, with $p_u\le p$ for each child $u$. Since $e_v>0$, we have $d_H(v)\le d_G(v)-1$. Thus
\begin{align*}
 (c_v+1)y_v
 &\le(c_v+1)d_H(v)p=(6-d_G(v))d_H(v)p\\
 &\le(6-d_G(v))(d_G(v)-1)p\le6p.
\end{align*}
The last inequality holds because $(6-d_G(v))(d_G(v)-1)\le\max\{5\cdot0,4\cdot1,3\cdot2\}=6$.
Also $c_v(d_H(v)+31)\le5(4+31)=175$. Hence our assumption on $k$ gives
\[
 k\ge6p+175\ge(c_v+1)y_v+c_v(d_H(v)+31).
\]
Recall from above that $e_v\le c_v-1$, so $ke_v\le k(c_v-1)$. Using this inequality and the lower bound on $k$, we obtain
\begin{align*}
 ke_v+y_v
 &\le (c_v-1)k+y_v\\
 &\le c_vk-(c_v+1)y_v-c_v(d_H(v)+31)+y_v\\
 &=c_v\bigl(k-y_v-d_H(v)-31\bigr).
\end{align*}
Dividing by $c_v$ and taking the ceiling gives $\lceil(ke_v+y_v)/c_v\rceil\le k-y_v-d_H(v)-31$, since the right side is an integer. Thus \eqref{eq:margin-count} gives $s_\sigma(v)\le k-30$, which proves (b).

Assume (a). To apply (b), we need a rooted spanning tree of $H$ for which $6p+175\le k$, where $p=\max_{v\in V(H)}p_v$. Choose a breadth-first spanning tree rooted at $r$. Since every vertex is within distance $h$ of $r$ in $H$, this tree has height at most $h$. Let $h_v$ be the \emph{height} of $v$ in the tree, that is, the maximum distance from $v$ to a descendant. We show by induction on $h_v$ that
$$
p_v\le100\cdot4^{h_v}-30.
$$

If $p_v\le64$, then the bound holds, since its right side is at least $70$. This includes every leaf, since a leaf has $y_v=0$ and hence $p_v\in\{0,34,64\}$. So assume $p_v>64$. By the definition of $p_v$ in (b), $v$ is a $4$-vertex with exactly 1 exterior neighbor, and $p_v=2y_v+34$. Thus $v$ has 3 neighbors in $H$. Since $p_v>64$ and $p_r=0$, we have $v\ne r$. Thus one of the 3 neighbors of $v$ in $H$ is its parent in the spanning tree, so $v$ has at most 2 children. For each child $u$, we have $h_u\le h_v-1$, so the induction hypothesis gives $p_u\le100\cdot4^{h_v-1}-30$. Summing over the children gives
$$
p_v=2\sum_{u\in\mathrm{Ch}(v)}p_u+34
\le4(100\cdot4^{h_v-1}-30)+34
=100\cdot4^{h_v}-86.
$$
This completes the induction.

Since $h_v\le h$ for every $v$, we have $p\le100\cdot4^h-30$. Hence
$$
6p+175\le600\cdot4^h-5\le1000\cdot4^h\le k,
$$
so (b) gives the required extension.
\end{proof}

\section{5-List Recoloring of Sparse Graphs}\label{sec:five}

Throughout this section, let $G$ be a graph, let $L$ be a $5$-assignment for $G$, and let $\alpha$ and $\beta$ be $L$-colorings of $G$.
Reducibility in this section is for lists of size 5, and degrees refer to $G$ unless we specify a smaller graph.
We first use the 
{\hyperref[lem:single-extension]{\textcolor{black}{Extension Lemma}}} 
to prove that several configurations are $k$-reducible. Then we use discharging to show that at least one of the configurations occurs when $\mad(G)<3-\epsilon$ and $k$ is sufficiently large in terms of $\epsilon$.

Our key reducible configurations are handled by Lemmas~\ref{lem:five-path}--\ref{lem:five-fan}.
Their proofs rely on the same idea: when a vertex $v$ is restored, a neighbor $w$ of $v$ with $s_{\sigma'}(w)<k$ helps to ensure that also $s_\sigma(v)<k$.
The following recurrence bounds the number of recolorings of each successive vertex we restore.

\begin{lem}[The Key Recursion]\label{surplus-lem}
Fix integers $\ell\ge1$ and $k\ge3\cdot2^\ell$. Let
\[
 a_0:=\lceil k/3\rceil+1\mbox{~~~~~and~~~~~}
 a_{i+1}:=\lceil(k+a_i)/2\rceil+1\mbox{~~~~~for all } i\in\{0,\ldots,\ell-1\},
\]
and let $b_i:=k-a_i$ for each $i\in\{0,\ldots,\ell\}$.
Now $a_i\le k$ for each $i\in\{0,\ldots,\ell\}$, and $a_i$ is nondecreasing over this range. Specifically,
\[
 b_0=\lfloor2k/3\rfloor-1\ge2^{\ell+1}-1\mbox{~~~~~and~~~~~}
  b_i\ge2^{\ell+1-i}-2
\mbox{~~~~~for all } i\in\{1,\ldots,\ell\}.
\]
\end{lem}
\begin{proof}
We first rewrite the recurrence in terms of $b_i$.
Substituting $a_i=k-b_i$ gives $a_{i+1}=\lceil(k+k-b_i)/2\rceil+1=k-\lfloor b_i/2\rfloor+1$, since $k$ is an integer.
Thus $b_{i+1}=k-a_{i+1}=k-(k-\lfloor b_i/2\rfloor+1)=\lfloor b_i/2\rfloor-1$.

We prove the claimed lower bounds by induction on $i$.
For the base case, $b_0=k-a_0=k-\lceil k/3\rceil-1=\lfloor2k/3\rfloor-1\ge2^{\ell+1}-1$, since $k\ge3\cdot2^\ell$.
Hence $b_1=\lfloor b_0/2\rfloor-1\ge\lfloor(2^{\ell+1}-1)/2\rfloor-1=2^\ell-2$.
Now suppose $i\in\{1,\ldots,\ell-1\}$ and $b_i\ge2^{\ell+1-i}-2$.
Thus, $b_{i+1}=\lfloor b_i/2\rfloor-1\ge\lfloor(2^{\ell+1-i}-2)/2\rfloor-1=2^{\ell-i}-2$.
This proves the claimed bounds, which are nonnegative for each $i\in\{0,\ldots,\ell\}$.
Hence, $a_i\le k$.

Finally, since $b_i\ge0$, we have $b_{i+1}=\lfloor b_i/2\rfloor-1\le b_i$.
Thus $a_{i+1}=k-b_{i+1}\ge k-b_i=a_i$.
\end{proof}

In the next 5 proofs, restoring a vertex means extending the current sequence by the 
{\hyperref[lem:single-extension]{\textcolor{black}{Extension Lemma}}},
 with $\alpha$ and $\beta$ restricted to the graph after the restoration.
Each extension preserves all recoloring counts on the graph before the restoration.
We use the $a_i$ from Lemma~\ref{surplus-lem} for the chosen $k$ and $\ell$.
A vertex restored with at most 1 neighbor present is recolored at most $a_0$ times.
A vertex restored with at most 2 neighbors present is recolored at most $a_{i+1}$ times if 
1 present neighbor is recolored at most $a_i$ times and each other present neighbor is 
recolored at most $k$ times.

\begin{lem}\label{lem:low-degree}
Every $1^-$-vertex is $k$-reducible for $k\ge2$.
\end{lem}
\begin{proof}
Fix a $1^-$-vertex $v$ and an integer $k\ge2$.
Let $\sigma'$ be a $k$-good recoloring sequence from $\alpha_{G-v}$ to $\beta_{G-v}$.
Since $v$ has at most 1 neighbor, $\sigma'$ recolors $N(v)$ at most $k$ times.
By the 
{\hyperref[lem:single-extension]{\textcolor{black}{Extension Lemma}}},
$\sigma'$ extends to a recoloring sequence $\sigma$ from $\alpha$ to $\beta$ with
$s_\sigma(v)\le\lceil k/(5-1-1)\rceil+1=\lceil k/3\rceil+1\le k$, since $k\ge2$.
And $s_\sigma(w)=s_{\sigma'}(w)$ for all $w\in V(G-v)$, so $\sigma$ is $k$-good.
\end{proof}

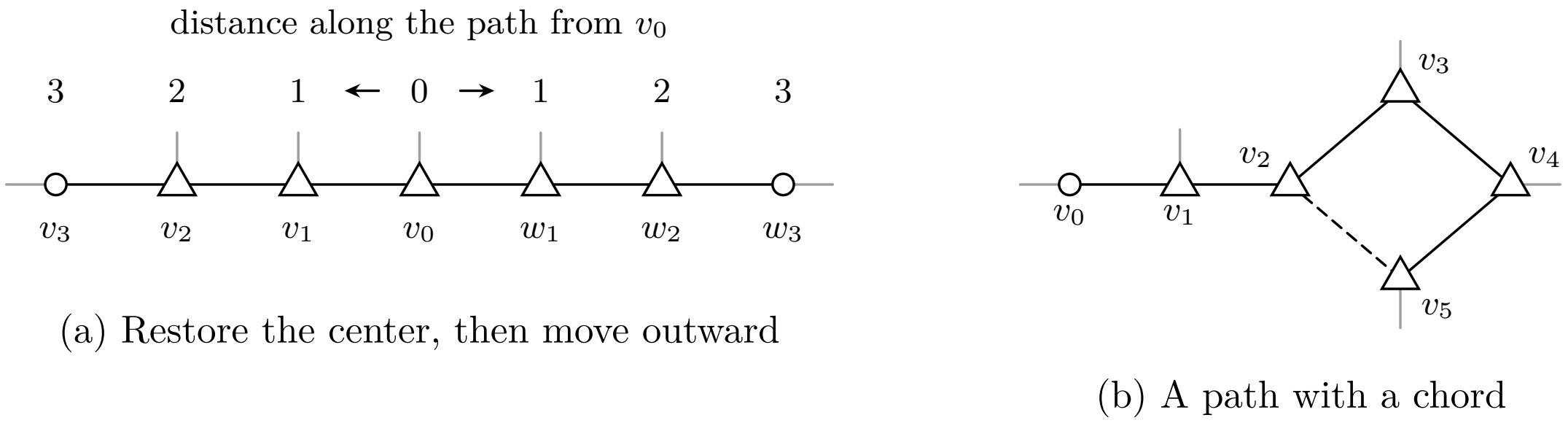
\begin{figure}[tbp]
\centering
\begin{tikzpicture}[x=1cm,y=1cm,font=\small]
\begin{scope}
  \draw (0,0)--(6.6,0);
  \draw[stub] (-.45,0)--(0,0) (6.6,0)--(7.05,0);
  \foreach \i in {1,...,5} {\draw[stub] (1.1*\i,0)--+(0,.47);}
  \foreach \i/\name/\distance in {0/v/3,1/v/2,2/v/1,3/v/0,4/w/1,5/w/2,6/w/3} {
    \ifnum\i=0\node[vertex] (v\i) at (1.1*\i,0) {};
    \else\ifnum\i=6\node[vertex] (v\i) at (1.1*\i,0) {};
    \else\node[three] (v\i) at (1.1*\i,0) {};\fi\fi
    \node[lab] at (1.1*\i,-.43) {$\name_{\distance}$};
    \node[lab] at (1.1*\i,.85) {$\distance$};
  }
  \draw[msg] (3,.85)--(2.55,.85);
  \draw[msg] (3.6,.85)--(4.05,.85);
  \node[lab] at (3.3,1.45) {distance along the path from $v_0$};
  \node[panel] at (3.3,-1.03) {(a) Restore the center, then move outward};
\end{scope}
\begin{scope}[xshift=9.2cm]
  \draw (0,0)--(1,0)--(2,0)--(3,.85)--(4,0)--(3,-.85);
  \draw[densely dashed] (3,-.85)--(2,0);
  \draw[stub] (0,0)--(-.45,0) (1,0)--(1,.5)
    (3,.85)--(3,1.3) (4,0)--(4.45,0) (3,-.85)--(3,-1.3);
  \node[vertex,label={[lab]below:$v_0$}] at (0,0) {};
  \node[three,label={[lab]below:$v_1$}] at (1,0) {};
  \node[three,label={[lab]above left:$v_2$}] at (2,0) {};
  \node[three,label={[lab]above right:$v_3$}] at (3,.85) {};
  \node[three,label={[lab]above right:$v_4$}] at (4,0) {};
  \node[three,label={[lab]below right:$v_5$}] at (3,-.85) {};
  \node[panel] at (2.1,-1.62) {(b) A path with a chord};
\end{scope}
\end{tikzpicture}
\caption{Two 5-list reductions. (a) On a path of length 6, each vertex at distance $i$ along the path from $v_0$ is recolored at most $a_i$ times. Vertices at the same distance may be restored in either order. (b) The dashed edge $v_2v_5$
is a chord of $v_0\cdots v_5$. The order
$v_5,v_4,v_3,v_2,v_1,v_0$ leaves at most 2 present neighbors after the
first restoration. Open circles denote $2$-vertices and triangles
denote $3$-vertices. Gray stubs indicate unshown edges.}
\label{fig:restoration}
\end{figure}

\begin{lem}[Paths]\label{lem:five-path}
Fix a positive integer $\ell$. A path of positive length at most $2\ell$ whose endpoints are $2$-vertices and whose internal vertices are $3$-vertices is $k$-reducible
whenever $k\ge3\cdot2^\ell$.
\end{lem}
\begin{proof}
Let $P$ be a path as in the statement, and let $\sigma'$ be a $k$-good recoloring sequence from $\alpha_{G-V(P)}$ to $\beta_{G-V(P)}$.
Choose a central vertex $v_0$ so that each of the 2 subpaths from $v_0$ to an endpoint has length at most $\ell$.
Label the vertices along these subpaths $v_1,v_2,\ldots$ and $w_1,w_2,\ldots$ in increasing distance from $v_0$, as in Figure~\ref{fig:restoration}(a).
Restore $v_0$ first, then restore the other vertices in order of increasing distance along $P$ from $v_0$. Let $\sigma$ be the resulting sequence.

When we restore $v_0$, at most 1 neighbor of $v_0$ is present, since every neighbor of $v_0$ along $P$ is absent. Thus $s_\sigma(v_0)\le a_0$.
Suppose $v_i$ is being restored. If $v_i$ is internal to $P$, then $v_{i+1}$ is absent, so at most 2 neighbors of $v_i$ are present. An endpoint already has degree 2 in $G$.
The preceding vertex $v_{i-1}$ is present and, by induction, is recolored at most $a_{i-1}$ times. 
Each other present neighbor is recolored at most $k$ times.
Thus, the {\hyperref[lem:single-extension]{\textcolor{black}{Extension Lemma}}} gives
\[
 s_\sigma(v_i)\le\lceil(a_{i-1}+k)/2\rceil+1=a_i.
\]
The same argument applies to $w_i$, with $v_0$ as the preceding vertex for $w_1$. By Lemma~\ref{surplus-lem}, $s_\sigma(x)\le k$ for all $x\in V(P)$. The same argument works when the path has chords. This finishes the proof.
\end{proof}

\begin{lem} 
\label{lem:five-cycle}
Fix a positive integer $\ell$. Let $P=v_0\cdots v_m$, where $m\le\ell$, where $v_0$ is a $2$-vertex, and where all other vertices of $P$ are $3$-vertices. If $P$ has a chord, then $G$ contains a $k$-reducible configuration whenever $k\ge3\cdot2^\ell$.
\end{lem}
\begin{proof}
Choose a chord $v_iv_j$ with $j\ge i+2$, as in Figure~\ref{fig:restoration}(b), and let $H:=G[\{v_0,\ldots,v_j\}]$.
Let $\sigma'$ be a $k$-good recoloring sequence from $\alpha_{G-V(H)}$ to $\beta_{G-V(H)}$.
Restore the vertices in the order $v_j,v_{j-1},\ldots,v_0$, and let $\sigma$ be the resulting sequence. When we restore $v_j$, both $v_{j-1}$ and its chord neighbor $v_i$ are absent, so $v_j$ has at most 1 neighbor present. Thus, the 
{\hyperref[lem:single-extension]{\textcolor{black}{Extension Lemma}}}
gives $s_\sigma(v_j)\le a_0$. Each subsequent vertex $v_t$ has at most 2 neighbors present. If $t\ge1$, then $v_{t-1}$ is still absent, and $v_0$ has degree 2. Moreover, $v_{t+1}$ was restored immediately before $v_t$. Thus, by the recurrence in Lemma~\ref{surplus-lem}, $s_\sigma(v_t)\le a_{j-t}$ for every $t\in\{0,\ldots,j\}$. Since $j\le\ell$, Lemma~\ref{surplus-lem} gives $s_\sigma(v_t)\le k$ for every $v_t\in V(H)$. Hence $H$ is $k$-reducible.
\end{proof}

\begin{lem} 
\label{lem:five-fan}
Fix a positive integer $\ell$, and let $x$ have degree $d\ge4$. If at least $d-1$ distinct neighbors of
$x$ start paths of length at most $\ell$ from $x$ to $2$-vertices, with all internal vertices $3$-vertices, then $G$ contains
a $k$-reducible configuration whenever $k\ge3\cdot2^\ell$.
Different paths may share internal vertices or endpoints.
\end{lem}
\begin{proof}
We repeat the argument of Lemma~\ref{lem:five-cycle} for all the paths simultaneously. Choose $d-1$ neighbors of $x$ satisfying the hypothesis. From each chosen neighbor, take a shortest path to a $2$-vertex in the subgraph induced by the $2$- and $3$-vertices. Each path has length at most $\ell-1$. Let $U$ be the union of their vertex sets, and let $H:=G[U\cup\{x\}]$.

Fix a $k$-good recoloring sequence on $G-V(H)$. We restore $x$ first. And we restore the vertices of $U$ in order of nonincreasing distance in $G[U]$ from the nearest $2$-vertex, breaking ties arbitrarily. By induction, each vertex at distance $\ell-i$ is recolored at most $a_i$ times. We omit further details, which are essentially identical to those in the proofs of Lemmas~\ref{lem:five-path} and~\ref{lem:five-cycle}.
\end{proof}

In the next section,
we will use discharging to show that one of the above reducible configurations must occur.
For this, we need to know that short paths from a $2$-vertex do not meet before reaching a $4^+$-vertex.
We record the precise statements in the next lemma.

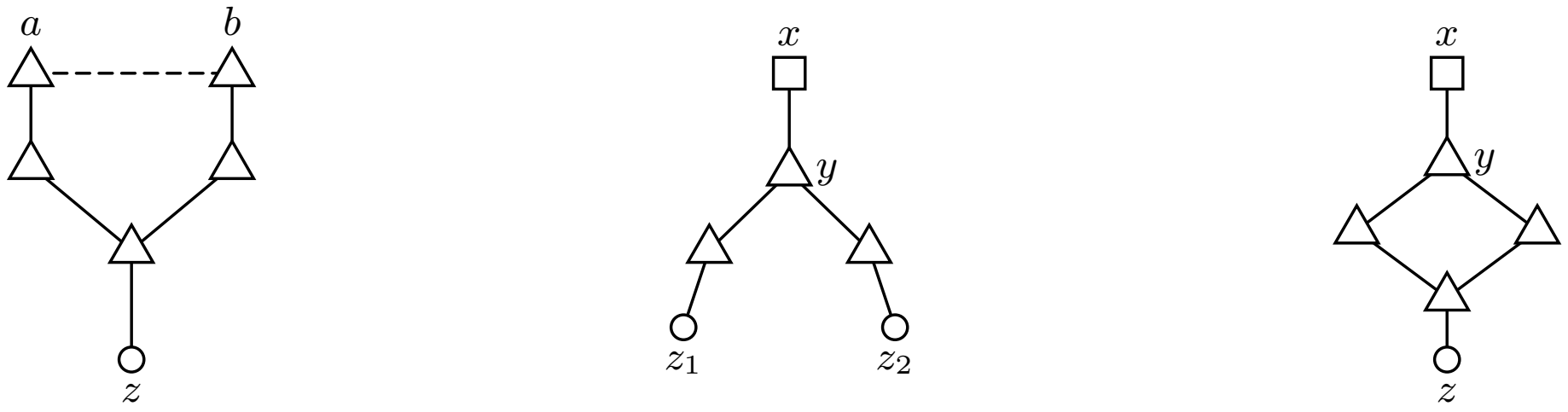
\begin{figure}[tbp]
\centering
\begin{tikzpicture}[x=1cm,y=1cm,font=\small]
\begin{scope}
  \draw (0,-.1)--(0,.75)--(-.78,1.4)--(-.78,2.12);
  \draw (0,.75)--(.78,1.4)--(.78,2.12);
  \draw[densely dashed] (-.78,2.12)--(.78,2.12);
  \node[vertex,label={[lab]below:$z$}] at (0,-.1) {};
  \node[three] at (0,.75) {};
  \node[three] at (-.78,1.4) {};
  \node[three] at (.78,1.4) {};
  \node[three,label={[lab]above:$a$}] at (-.78,2.12) {};
  \node[three,label={[lab]above:$b$}] at (.78,2.12) {};
  \node[panel] at (0,-.85) {(a) Edge $ab$ outside the tree};
\end{scope}
\begin{scope}[xshift=5.1cm]
  \draw (-.82,.15)--(-.62,.75)--(0,1.35)--(0,2.12);
  \draw (.82,.15)--(.62,.75)--(0,1.35);
  \node[vertex,label={[lab]below:$z_1$}] at (-.82,.15) {};
  \node[vertex,label={[lab]below:$z_2$}] at (.82,.15) {};
  \node[three] at (-.62,.75) {};
  \node[three] at (.62,.75) {};
  \node[three,label={[lab]right:$y$}] at (0,1.35) {};
  \node[four,label={[lab]above:$x$}] at (0,2.12) {};
  \node[panel] at (0,-.85) {(b) Distinct starting vertices};
\end{scope}
\begin{scope}[xshift=10.2cm]
  \draw (0,-.1)--(0,.38)--(-.7,.9)--(0,1.43)--(0,2.12);
  \draw (0,.38)--(.7,.9)--(0,1.43);
  \node[vertex,label={[lab]below:$z$}] at (0,-.1) {};
  \node[three] at (0,.38) {};
  \node[three] at (-.7,.9) {};
  \node[three] at (.7,.9) {};
  \node[three,label={[lab]right:$y$}] at (0,1.43) {};
  \node[four,label={[lab]above:$x$}] at (0,2.12) {};
  \node[panel] at (0,-.85) {(c) The same starting vertex};
\end{scope}
\end{tikzpicture}
\caption{The configurations used in the proof of Lemma~\ref{collision-lem}.
In (a), the dashed edge $ab$ closes a cycle with the 2 tree paths from $z$.
In (b), deleting $x$ leaves a path between $z_1$ and $z_2$.
In (c), deleting $x$ leaves a cycle reached from $z$.
Circles denote $2$-vertices, triangles denote $3$-vertices, and squares denote $4^+$-vertices. Only edges used in the argument are shown.}
\label{fig:collisions}
\end{figure}

\begin{lem}\label{collision-lem}
Fix a positive integer $h$ and an integer $k$ with $k\ge3\cdot4^h$. Suppose that $G$ has minimum degree at least 2. If $G$ has no $k$-reducible configuration, then the following 3 properties hold.
\begin{enumerate}[label=(\roman*)]
\item No path of length at most $2h$ has distinct $2$-vertex endpoints
and only $3$-vertices as internal vertices.
\item Let $z$ be a $2$-vertex. Its \emph{depth-$h$ exploration}
is the set $X$ of $3$-vertices joined to $z$ by a path of length at most $h$ whose internal vertices are all $3$-vertices.
Call a vertex of degree other than 3 a \emph{terminal} if such a path from $z$ ends at that vertex.
Now $G[\{z\}\cup X]$ is a tree, the \emph{exploration tree} of $z$, and every terminal is a $4^+$-vertex.
\item No 2 distinct paths of length at most $h$ from $2$-vertices to
the same $4^+$-vertex, with only $3$-vertices as internal
vertices, have the same last edge. The paths may start at the same $2$-vertex.
\end{enumerate}
\end{lem}
\begin{proof}
Use $\ell=2h$ in Lemmas~\ref{lem:five-path}--\ref{lem:five-fan}.
Part (i) follows from Lemma~\ref{lem:five-path}. In (ii), a $2$-vertex terminal would give a path forbidden by (i), so every terminal is a $4^+$-vertex.
Each vertex of $X$ is within distance $h$ of $z$ in $G[\{z\}\cup X]$, since all internal vertices on the path from $z$ also belong to $X$.
Take a breadth-first spanning tree of $G[\{z\}\cup X]$ rooted at $z$.
Suppose an edge $ab$ lies outside the spanning tree. The tree paths from $z$ to $a$ and $b$, together with $ab$, form a cycle and a path from $z$ to the cycle, as in Figure~\ref{fig:collisions}(a).
The union has at most $2h+1$ edges. Follow the path from $z$ to the cycle, then traverse all but the final edge of the cycle.
The resulting path has length at most $2h$ and has the omitted edge as a chord. Lemma~\ref{lem:five-cycle} now gives a $k$-reducible configuration.

For (iii), suppose 2 distinct paths end with the same edge $yx$ at a $4^+$-vertex $x$.
Delete $x$ from both paths. If the starting vertices $z_1$ and $z_2$ are distinct, then the 2 remaining paths meet at $y$, as in Figure~\ref{fig:collisions}(b). Their union contains a path from $z_1$ to $z_2$ of length at most $2h-2$, contrary to (i).
Otherwise the 2 remaining paths start at the same $2$-vertex $z$ and end at $y$. Their union contains a cycle and a path from $z$ to the cycle, as in Figure~\ref{fig:collisions}(c), with at most $2h-2$ edges in total.
As in (ii), we obtain a path of length at most $2h-3$ with a chord, and Lemma~\ref{lem:five-cycle} applies again.
\end{proof}

\subsection{Discharging}\label{sec:five-discharging}

We prove Main Theorem~\ref{thm:five} using
the reducible configurations of Section~\ref{sec:five}.

\begin{proof}[Proof of Main Theorem~\ref{thm:five}]
If $\epsilon\ge1$, then $\mad(G)<2$, so $G$ is a forest. 
By Lemma~\ref{lem:low-degree}, we delete a $1^-$-vertex 
and prove the claim by induction, with $k=2$. 
So assume $\epsilon\in(0,1)$. Let $h:=\lceil\log_2((1+\epsilon)/(2\epsilon))\rceil$ and $k:=3\cdot4^h$. Now $h\ge1$, and since $2^h<(1+\epsilon)/\epsilon$, we have $k<3(1+1/\epsilon)^2$.

Suppose the theorem fails for this choice of $k$, and choose a counterexample $G,L,\alpha,\beta$ with the fewest vertices.
The graph $G$ contains no $k$-reducible set and has minimum degree at least 2 by Lemma~\ref{lem:low-degree}. Thus Lemma~\ref{collision-lem} applies.

We give each vertex $v$ initial charge $d(v)$, and let $\mu:=(1-\epsilon)/2$.
For each $2$-vertex $z$ and each incident edge $zy$, we apply R1 if possible and R2 otherwise.
\begin{description}[style=multiline,leftmargin=2.5em,labelwidth=2em]
\item[R1.] If a path from $z$ to a $4^+$-vertex starts with $zy$, has length at most $h$, and has only $3$-vertices as internal vertices, then we choose one such path. The $4^+$-vertex at the end of the chosen path sends charge $\mu$ to $z$.
\item[R2.] If no path as in R1 exists, then $z$ receives charge $\epsilon$ from each $3$-vertex joined to $z$ by a path of length at most $h$ that starts with $zy$ and contains only $3$-vertices after $z$.
\end{description}

\medskip
\noindent\textbf{Case 1: $\bm{d(v)=2}$.}
For each incident edge $vy$ to which R1 applies, $v$ receives $\mu$.
Suppose instead that R2 applies to $vy$. The neighbor $y$ is a $3$-vertex by Lemma~\ref{collision-lem}(i) and the hypothesis of R2.
Let $w$ be a vertex at distance less than $h$ reached through $vy$ in the exploration tree of $v$. The 2 neighbors of $w$ other than the preceding vertex on the path from $v$ must both lie farther from $v$ in the tree.
A neighbor already on the path would create a cycle in the tree. Any other neighbor extends the path by 1 edge and must be a $3$-vertex, by Lemma~\ref{collision-lem}(ii) and the hypothesis of R2.
Thus, the number of vertices that send charge to $v$ for the edge $vy$ is $1+2+\cdots+2^{h-1}=2^h-1$. Recall that $h=\lceil\log_2((1+\epsilon)/(2\epsilon))\rceil$, so $2^h\ge(1+\epsilon)/(2\epsilon)$. Thus, the total charge received by $v$ for the edge $vy$ is at least
$$
\epsilon(2^h-1)\ge\epsilon\left(\frac{1+\epsilon}{2\epsilon}-1\right)=\epsilon\left(\frac{1-\epsilon}{2\epsilon}\right)=\mu.
$$
Each incident edge therefore brings $v$ at least $\mu$, so $v$ finishes with charge at least $2+2\mu=3-\epsilon$.

\medskip
\noindent\textbf{Case 2: $\bm{d(v)=3}$.}
If $v$ sends charge to distinct $2$-vertices under R2, then the 2 paths from those vertices to $v$ give a path between distinct $2$-vertices of length at most $2h$, contrary to Lemma~\ref{collision-lem}(i).
The vertex $v$ also cannot send charge twice to the same $2$-vertex $z$, since the exploration tree of $z$ contains a unique path from $z$ to $v$.
Thus, $v$ sends at most $\epsilon$ and retains at least $3-\epsilon$.

\medskip
\noindent\textbf{Case 3: $\bm{d(v)\ge4}$.}
Let $d:=d(v)$. Each payment from $v$ comes from R1 and corresponds to a chosen path ending at $v$.
The paths for distinct payments start at distinct $2$-vertices or along distinct edges at the same $2$-vertex. By Lemma~\ref{collision-lem}(iii), these paths end with distinct edges.
If $v$ makes at least $d-1$ payments, reversing the corresponding paths yields a $k$-reducible configuration 
by Lemma~\ref{lem:five-fan}, with $\ell=2h$.
Thus, $v$ makes at most $d-2$ payments, each of charge $(1-\epsilon)/2$, so retains at least
$$
d-(d-2)(1-\epsilon)/2=(2d-d+2+\epsilon d-2\epsilon)/2=(1+\epsilon)d/2+1-\epsilon\ge3+\epsilon.
$$

Every vertex finishes with charge at least $3-\epsilon$.
Since the total charge is unchanged, the average degree of $G$ is at least $3-\epsilon$, contradicting the hypothesis.
\end{proof}

\section{6-List Recoloring of Sparse Graphs}\label{sec:six}

In this section, we prove Main Theorem~\ref{thm:six}. We fix a minimal counterexample and find a family of configurations that it cannot contain. Lemma~\ref{lem:six-structure}, before the discharging argument, collects every structural property used later.
In Section~\ref{sec:six-discharging} 
we use a discharging argument, and Lemma~\ref{lem:six-structure},
to contradict our hypothesis on maximum average degree.

If $\eps\ge3/4$, then the hypothesis of Main Theorem~\ref{thm:six} gives
$\mad(G)<3$. Every nonempty subgraph then has a $2^-$-vertex. 
By induction, Lemma~\ref{lem:single-extension} gives a
$3$-good sequence, since $\lceil2\cdot3/3\rceil+1=3$.

Thus, we fix $\eps\in(0,3/4)$, let
$\tau:=\lceil1/\eps\rceil$, let $k:=1000\cdot4^{\tau}$, and suppose the
theorem fails. Choose a counterexample $G,L,\alpha,\beta$ with the
fewest vertices, and let $n:=|V(G)|$. As noted in the introduction, $G$
contains no $k$-reducible configuration. Since $\eps<3/4$, we have $\tau\ge2$, so
$k=k_0(\tau)\ge k_0(2)$ in the notation of Lemma~\ref{lem:margin}\ref{lem:margin-radius}. 
Unless stated otherwise, all degrees refer to $G$.

\begin{lem}\label{lem:preliminary}
The following 3 properties hold.
\begin{enumerate}[label=(\roman*)]
\item The minimum degree of $G$ is at least $3$.
\item Every $3$-vertex has at most one $3$-neighbor.
\item Every $4$-vertex has at most three $3$-neighbors.
\end{enumerate}
\end{lem}
\begin{proof}
For (i), fix a $2^-$-vertex $v$. Let $c:=|L(v)|-d(v)-1$. Now $c\ge3$, and the neighbors of $v$ are recolored 
at most $2k$ times in total. So $v$ is
reducible by Lemma~\ref{lem:single-extension}, since
$\lceil2k/3\rceil+1\le k$ for $k\ge3$.

For (ii), suppose a $3$-vertex $r$ has two $3$-neighbors. Take $H$
induced by these $3$ vertices, rooted at $r$. Each vertex is a $3$-vertex with at least one neighbor in $H$, so it has at most
$2=5-3$ neighbors outside $H$; the root $r$ has at least $2$ neighbors
in $H$, so it has at most $1<5-3$ neighbors outside $H$. Every vertex
of $H$ is within distance $1$ of $r$. Lemma~\ref{lem:margin}\ref{lem:margin-radius} applies
since $k\ge k_0(1)$, and $V(H)$ is a $k$-reducible configuration, a
contradiction.

For (iii), suppose a $4$-vertex $r$ has four $3$-neighbors. Let
$H:=G[N[r]]$, rooted at $r$. Now $d_H(r)=4$, so $r$ has
$0<5-4$ neighbors outside $H$. Each other vertex of $H$ is a $3$-vertex
and is adjacent to $r$, so it has at most $2=5-3$ neighbors outside $H$.
Every vertex of $H$ is within distance 1 of $r$, so
Lemma~\ref{lem:margin}\ref{lem:margin-radius} again gives a contradiction.
\end{proof}

Call a $3$-vertex \emph{weak} if it has a $3$-neighbor, and
\emph{non-weak} if it has none. Denote the sets of these vertices by $W$ and $U$.
By Lemma~\ref{lem:preliminary}(ii), the edges induced by $W$ form a
matching. Suppose a $4$-vertex $v$ has three $3$-neighbors, one of which is a weak vertex $r$. Let $x$ be the $3$-neighbor of $r$, and let $H$ be induced by $v$, its three $3$-neighbors, and $x$. In $H$, the vertex $v$ has at least three neighbors, every $3$-vertex has at least one, and $r$ has at least two (namely $v$ and $x$). Every vertex of $H$ is within distance 2 of $r$. Thus Lemma~\ref{lem:margin}\ref{lem:margin-radius} applies with root $r$, contradicting minimality.

Call a $4$-vertex \emph{very weak} if it has three $3$-neighbors, and denote the set of these vertices by $Z$. As just shown, all three $3$-neighbors are non-weak. By Lemma~\ref{lem:preliminary}(i) and (iii), its fourth neighbor has degree at least 4.

\begin{figure}[tbp]
\centering
\begin{tikzpicture}[x=1cm,y=1cm,font=\small]
\begin{scope}
  \draw (0,0)--(1.6,0)--(3.2,0);
  \draw[stub] (1.6,0)--(1.6,.6)
    (3.2,0)--(3.85,.55) (3.2,0)--(3.85,-.55);
  \node[boundary,label={[lab]below:$z$}] at (0,0) {};
  \node[weak,label={[lab]below:$v$}] at (1.6,0) {};
  \node[weak,label={[lab]below:$w$}] at (3.2,0) {};
  \node[lab] at (0,.9) {$s(z)\le k-30$};
  \node[lab] at (1.6,-.8) {$s(v)\le k-7$};
  \node[lab] at (3.5,-.8) {$s(w)\le k$};
  \node[panel] at (1.7,-1.55) {(a) A weak pair};
\end{scope}
\begin{scope}[xshift=7.8cm]
  \draw (0,0)--(1.65,0)--(3.25,1.05)
    (1.65,0)--(3.25,0) (1.65,0)--(3.25,-1.05);
  \foreach \yy in {-1.05,0,1.05} {
    \draw[stub] (3.25,\yy)--+(0.5,.22) (3.25,\yy)--+(.5,-.22);
    \node[three] at (3.25,\yy) {};
  }
  \node[boundary,label={[lab]below:$z$}] at (0,0) {};
  \node[veryweak,label={[lab]below:$w$}] at (1.65,0) {};
  \node[lab] at (0,.9) {$s(z)\le k-30$};
  \node[lab] at (1.65,-.8) {$s(w)\le k-2$};
  \node[lab,anchor=west] at (3.9,0) {$s\le k$};
  \node[panel] at (2,-1.55) {(b) A star attachment};
\end{scope}
\end{tikzpicture}
\caption{The two attachments in Lemma~\ref{lem:restore}, with the resulting
recoloring bounds, where $s(v)$ counts the moves at $v$. If $s(z)\le k-30$, then each vertex of the attachment can be restored with at most $k$ recolorings. Black triangles are weak
$3$-vertices, open triangles are non-weak $3$-vertices,
and the black square is a very weak $4$-vertex. Gray stubs
indicate unshown edges; the gray vertex has no prescribed degree.}
\label{fig:attachments}
\end{figure}
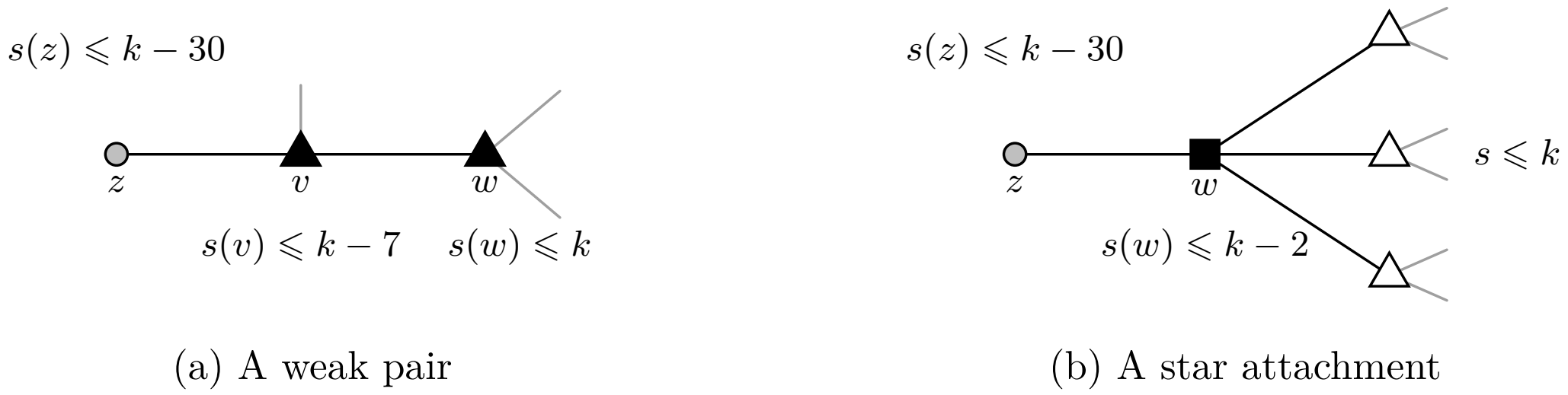

We use two kinds of \emph{attachment}, shown in
Figure~\ref{fig:attachments}: a \emph{weak pair}, consisting of the two
endpoints of an edge in $G[W]$, and a \emph{star attachment}, consisting
of a very weak vertex and its three $3$-neighbors. Each star attachment
induces $K_{1,3}$, since its leaves are non-weak. We show that these
attachments are disjoint and have no edges between them. Lemma~\ref{lem:restore} allows us to restore each attachment separately if its specified exterior neighbor is recolored at most $k-30$ times.

\begin{lem}\label{lem:disjoint}
Distinct attachments are vertex-disjoint, and no edge joins two distinct
attachments.
\end{lem}
\begin{proof}
The assertion for two weak pairs follows from
Lemma~\ref{lem:preliminary}(ii). A leaf in a star attachment is non-weak,
so it belongs to no weak pair and has no edge to a weak pair. A star
center has only non-weak $3$-neighbors, so it also has no edge to a weak
pair.

Suppose two star attachments share a leaf $r$. Take $H$ induced by
their union, rooted at $r$. Both centers have at least three neighbors
in $H$, and every leaf has at least one. The root $r$ is a $3$-vertex
and at least two neighbors in $H$. Every vertex of $H$ is within
distance two of $r$. Lemma~\ref{lem:margin}\ref{lem:margin-radius} applies, contradicting
minimality. Hence distinct star attachments are disjoint.

Suppose their centers are adjacent. Their induced union, rooted at one
of the centers, again has every vertex within distance two of the root.
That root has all 4 neighbors in the union; the other center has at
least three, and every leaf has at least 1. Lemma~\ref{lem:margin}\ref{lem:margin-radius}
again gives a contradiction. An edge from one center to another star's
leaf would make that leaf a shared leaf. Edges between leaves are
impossible because they are non-weak $3$-vertices. This exhausts all
possible edges. All applications are valid since $k\ge k_0(2)$.
\end{proof}

\begin{lem}[Restoring an attachment]\label{lem:restore}
Fix a $k$-good recoloring sequence on the complement of one attachment, 
where $k\ge30$. See Figure~\ref{fig:attachments}.
\begin{enumerate}[label=(\roman*)]
\item A weak pair can be restored with at most $k$ moves per vertex if
one endpoint has an exterior neighbor recolored at most $k-30$ times.
\item A star attachment can be restored with at most $k$ moves per
vertex if the center's unique exterior neighbor is recolored at most
$k-30$ times.
\end{enumerate}
In each case all exterior moves, including their counts, are preserved.
\end{lem}
\begin{proof}
For (i), write the weak pair as $vw$, where $v$ has the specified
exterior neighbor. Root its spanning tree at $v$, and let $p_v:=0$ and $p_w:=4$ in the \hyperref[lem:general-extension]{\textcolor{black}{Generalized Extension Lemma}}. Both vertices have $c_v=c_w=2$. We also let 
$m_v:=2k-30$ and $m_w:=2k$, and we have $y_v=4$ and $y_w=0$. Since $k\ge30$, we have $(c_w+1)p_w=12\le m_w$. 
By \eqref{eq:interruption-bound} and Lemma~\ref{lem:target-correction}, we get $s_{\sigma}(w)\le \lceil(2k-4)/2\rceil+2=k$, and we get $s_{\sigma}(v)\le \lceil(2k-30+4)/2\rceil+4+2=k-7$.

For (ii), root the star at its $4$-vertex center. Choose $p_v=0$ for the center and $p_v=4$ for each leaf. Each leaf has $m_v=2k$ and is recolored at most $k$ times by the same calculation. The center has $c_v=1$, $m_v=k-30$, and $y_v=3\cdot4=12$. 
Thus, $s_{\sigma}(v)\le k-30+12+12+4=k-2$.
\end{proof}

\theoremstyle{definition}
\newtheorem{dischdef}[lem]{Definition}
\newcommand{\dred}{d_{\mathrm{red}}}
\newcommand{\need}{\operatorname{need}}
\newcommand{\charge}{\operatorname{ch}}

\begin{dischdef}\label{def:reduced-degrees}
We form $G_{\mathrm{red}}$ from $G$ by deleting the weak $3$-vertices and the very weak $4$-vertices. And we form $Q$ from $G_{\mathrm{red}}$ by also deleting the non-weak $3$-vertices. For each $v\in V(Q)$, write $d(v)$, $\dred(v)$, and $d_Q(v)$ for its degrees in $G$, $G_{\mathrm{red}}$, and $Q$. If $S$ is an induced subgraph of $Q$ and $v\in V(S)$, then
$$
d(v)\ge\dred(v)\ge d_Q(v)\ge d_S(v).
$$
A \emph{support subgraph of radius $\rho$ at $r$} is a connected induced subgraph $S$ of $Q$ containing $r$ such that every vertex is within distance $\rho$ of $r$ in $S$, and every $v\in V(S)$ satisfies
$$
\dred(v)\le4 \qquad\text{and}\qquad d_Q(v)-d_S(v)\le5-\dred(v),
$$
with strict inequality in the second bound at $r$.
\end{dischdef}
Here $d_Q(v)-d_S(v)$ counts the neighbors of $v$ in $Q$ outside $S$. The next lemma uses this count to verify the hypothesis in Lemma~\ref{lem:margin}\ref{lem:margin-radius}.

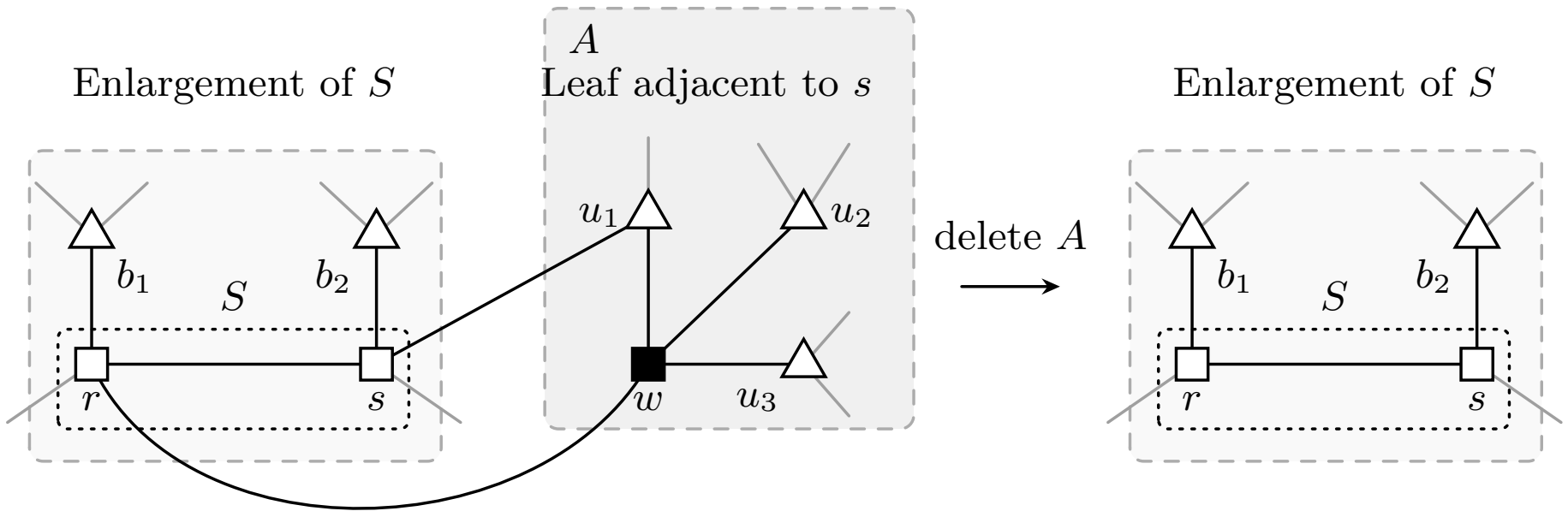
\begin{figure}[tbp]
\centering
\begin{tikzpicture}[x=1cm,y=1cm,font=\small]
\begin{scope}
  \draw[region] (-.48,-.75) rectangle (2.7,1.65);
  \node[lab] at (1.1,2.15) {Enlargement of $S$};
  \draw[region,fill=gray!12] (3.5,-.50) rectangle (6.35,2.75);
  \node[lab,anchor=north west] at (3.6,2.7) {$A$};
  \draw[rounded corners=2pt,dotted] (-.26,-.50) rectangle (2.45,.27);
  \node[lab] at (1.1,.53) {$S$};
  \draw (0,0)--(2.2,0) (0,0)--(0,1) (2.2,0)--(2.2,1)
    (0,0) to[out=-65,in=-120] (4.3,0)
    (2.2,0)--(4.3,1.15)
    (4.3,0)--(4.3,1.15) (4.3,0)--(5.5,1.15)
    (4.3,0)--(5.5,0);
  \draw[stub] (0,0)--(-.65,-.45) (2.2,0)--(2.85,-.45)
    (0,1)--(-.43,1.4) (0,1)--(.43,1.4)
    (2.2,1)--(1.77,1.4) (2.2,1)--(2.63,1.4)
    (4.3,1.15)--(4.3,1.75)
    (5.5,1.15)--(5.15,1.7) (5.5,1.15)--(5.85,1.7)
    (5.5,0)--(5.85,.4) (5.5,0)--(5.85,-.4);
  \node[four,label={[lab]below:$r$}] at (0,0) {};
  \node[four,label={[lab]below:$s$}] at (2.2,0) {};
  \node[three,label={[lab]below right:$b_1$}] at (0,1) {};
  \node[three,label={[lab]below left:$b_2$}] at (2.2,1) {};
  \node[veryweak,label={[lab]below:$w$}] at (4.3,0) {};
  \node[three,label={[lab]left:$u_1$}] at (4.3,1.15) {};
  \node[three,label={[lab]right:$u_2$}] at (5.5,1.15) {};
  \node[three,label={[lab]below left:$u_3$}] at (5.5,0) {};
  \node[lab] at (4.75,2.15) {Leaf adjacent to $s$};
  \node[panel] at (2.7,-1.2) {(a) Select $S$ and the adjacent attachment};
\end{scope}
\draw[msg] (6.65,.6)--(7.55,.6);
\node[lab] at (7.1,1) {delete $A$};
\begin{scope}[xshift=8.5cm]
  \draw[region] (-.48,-.75) rectangle (2.7,1.65);
  \node[lab] at (1.1,2.15) {Enlargement of $S$};
  \draw[rounded corners=2pt,dotted] (-.26,-.50) rectangle (2.45,.27);
  \draw (0,0)--(2.2,0) (0,0)--(0,1) (2.2,0)--(2.2,1);
  \draw[stub] (0,0)--(-.65,-.45) (2.2,0)--(2.85,-.45)
    (0,1)--(-.43,1.4) (0,1)--(.43,1.4)
    (2.2,1)--(1.77,1.4) (2.2,1)--(2.63,1.4);
  \node[four,label={[lab]below:$r$}] at (0,0) {};
  \node[four,label={[lab]below:$s$}] at (2.2,0) {};
  \node[three,label={[lab]below right:$b_1$}] at (0,1) {};
  \node[three,label={[lab]below left:$b_2$}] at (2.2,1) {};
  \node[lab] at (1.1,.53) {$S$};
  \node[panel] at (1.1,-1.2) {(b) Extend in $G-A$, then restore $A$};
\end{scope}
\end{tikzpicture}
\caption{Lifting a support subgraph in Lemma~\ref{lem:certificate}. Here
$V(S)=\{r,s\}$ and $A$ is the star attachment with center $w$. Deleting $A$ removes $u_1$, although it is adjacent to $s$. Thus the enlargement adds only $b_1$ and $b_2$ to $S$. Here the exterior-degree bound in Definition~\ref{def:reduced-degrees} is strict at $r$ and holds with equality at $s$. Shapes record
degrees in $G$ throughout; gray stubs lead to unshown $4^+$-vertices.}
\label{fig:lifting}
\end{figure}

\begin{lem}[Support subgraphs are reducible]\label{lem:certificate}
If $Q$ contains a support subgraph of radius $\rho$ at some vertex and
$k\ge1000\cdot4^{\rho+1}$, then $G$ has a $k$-reducible configuration.
\end{lem}
\begin{proof}
Let $S$ be a support subgraph of radius $\rho$ at $r$. Select every weak
pair with an endpoint adjacent to $S$, and every star attachment whose
center is adjacent to $S$. Let $A$ be the union of the selected
attachments. By Lemma~\ref{lem:disjoint}, they are disjoint and have no
edges between them. Temporarily delete $A$. Enlarge $S$ by adding every remaining neighbor of $S$ that had degree 3 in $G$, and take the induced subgraph; call it $H$. See Figure~\ref{fig:lifting}. Each added vertex has a neighbor in $S$, so the enlargement is connected and its radius at $r$ is at most $\rho+1$.

Since $k\ge 1000\cdot 4^{\rho+1}$, it remains to check the degree hypotheses
of Lemma~\ref{lem:margin}\ref{lem:margin-radius} for $H$ in $G-A$.
For each $v\in V(H)$, let $e_v$ count its neighbors in $G-A$ outside $H$.
We need $d_{G-A}(v)\le 4$ and $e_v\le 5-d_{G-A}(v)$, with the second
inequality strict at $r$. First fix $v\in V(S)$. We deleted every weak
$3$-neighbor and every very weak $4$-neighbor of $v$, so
$d_{G-A}(v)\le \dred(v)\le 4$. By our choice of $H$, every remaining
neighbor of $v$ that had degree $3$ in $G$ lies in $H$. Thus the neighbors
counted by $e_v$ are precisely the neighbors of $v$ in $Q-S$. Since $S$
is a support subgraph, we have
$$
e_v=d_Q(v)-d_S(v)\le 5-\dred(v)\le 5-d_{G-A}(v),
$$
with the first inequality strict at $r$. This verifies both degree bounds
for vertices of $S$. Now instead consider $v\in V(H)\setminus V(S)$.
Each such $v$ had degree $3$ in $G$ and has a neighbor in $S$. Thus
$d_{G-A}(v)\le 3$ and at most two of its neighbors lie outside $H$, so
$e_v\le 2\le 5-d_{G-A}(v)$.

Take any prescribed $k$-good sequence outside the enlargement in $G-A$. Since $k\ge1000\cdot4^{\rho+1}$, Lemma~\ref{lem:margin}\ref{lem:margin-radius} extends the sequence over the enlargement while recoloring each of its vertices at most $k-30$ times.  By Lemma~\ref{lem:restore} we restore the
selected attachments one at a time.
Each selected weak pair has a designated exterior neighbor in $S$ at
one endpoint; and each selected star center has its unique exterior neighbor
in $S$. In each case, the exterior neighbor in $S$ is recolored at most $k-30$ times, as required by Lemma~\ref{lem:restore}. Since attachments are
pairwise anticomplete, restoring one does not add an exterior neighbor
to another. Shared exterior neighbors cause no extra moves: extensions
preserve their entire prescribed sequences. Let $\sigma$ be the resulting sequence. Thus, $s_\sigma(v)\le k$ for all $v\in V(G)$, so the vertices of the enlargement together with $A$ form a $k$-reducible set. 
\end{proof}

We summarize the configurations excluded so far. The discharging
argument in Section~\ref{sec:six-discharging} uses only the following
lemma.

\begin{lem}[Structure of the minimal counterexample]\label{lem:six-structure}
The graph $G$ has the following properties.
\begin{enumerate}[label=\textup{(S\arabic*)}]
\item\label{S1} $\delta(G)\ge3$, and every $3$-vertex has at most one
$3$-neighbor.
\item\label{S2} Every $4$-vertex has at most three $3$-neighbors.
\item\label{S3} Distinct attachments are vertex-disjoint and no edge
joins two of them. In particular, the neighbor of a very weak vertex
outside its star attachment lies in $Q$.
\item\label{S4} $Q$ contains no support subgraph of radius at most $\tau-1$.
\item\label{S5} If $v\in V(Q)$ and $\dred(v)\le4$, then $\dred(v)+d_Q(v)\ge5$.
\end{enumerate}
\end{lem}
\begin{proof}
Properties \ref{S1} and \ref{S2} are Lemma~\ref{lem:preliminary}, and
the first assertion of \ref{S3} is Lemma~\ref{lem:disjoint}. For the
second, let $x$ be the fourth neighbor of a very weak vertex $w$. We
showed that $x$ is a $4^+$-vertex, so $x\notin U\cup W$. If $x\in Z$,
then the star attachments centered at $w$ and $x$ would be joined by the
edge $wx$, contrary to Lemma~\ref{lem:disjoint}. Hence $x\in V(Q)$.

For \ref{S4}, a support subgraph of radius $\rho\le\tau-1$ together with
$k=k_0(\tau)\ge k_0(\rho+1)$ gives a $k$-reducible set by
Lemma~\ref{lem:certificate}, contradicting the minimality of $G$.

For \ref{S5}, suppose $\dred(v)\le4$ and $\dred(v)+d_Q(v)<5$. Let $S:=Q[\{v\}]$. Since $d_S(v)=0$, the strict inequality required at the root holds:
$$
d_Q(v)-d_S(v)=d_Q(v)<5-\dred(v).
$$
Thus $S$ is a support subgraph of radius 0 at $v$, contrary to \ref{S4}.
\end{proof}

\subsection{Discharging}\label{sec:six-discharging}
Recall that a weak $3$-vertex has a $3$-neighbor, and a very weak $4$-vertex has three non-weak $3$-neighbors. Recall from Definition~\ref{def:reduced-degrees} that $\dred(v)$ counts the neighbors remaining after we delete the weak $3$-vertices and the very weak $4$-vertices, and $d_Q(v)$ counts those remaining after we also delete the non-weak $3$-vertices. For each $v\in V(Q)$ with $\dred(v)\le4$, let
$$
\hypertarget{need-def}{\need(v)}:=2\dred(v)-5-\bigl(\dred(v)-d_Q(v)\bigr)=\dred(v)+d_Q(v)-5.
$$
By \ref{S5}, $\need(v)\ge0$. We seek $U\subseteq V(Q)$ and a root $r\in U$ such that $Q[U]$ is a support subgraph at $r$; let $S:=Q[U]$. If we include $v$ in $U$, then $\dred(v)\le4$ and at least $\need(v)$ of its neighbors must also lie in $U$ (at least $\need(r)+1$ when $v=r$). Vertices outside $U$ have no such requirement. To see where this neighbor count comes from, recall the degree condition in Lemma~\ref{lem:margin}\ref{lem:margin-radius}. A vertex of degree 4 needs at least 3 neighbors inside the subgraph being restored, and a vertex of degree 3 needs at least 1. In general, at degree $\dred(v)$ we need $2\dred(v)-5$ neighbors inside. Of these, $\dred(v)-d_Q(v)$ are already accounted for: they are the non-weak $3$-neighbors that Lemma~\ref{lem:certificate} includes when enlarging $S$. If one of them is deleted with a star attachment, then the degree of $v$ drops by 1 and the number of neighbors needed inside drops by 2. Thus, for each $v$ we include, $\need(v)$ counts the neighbors still needed in $U$, with one extra required at the root.

\paragraph{Proof overview.}
We find $S$ by keeping track of which vertices can help which neighbors. Suppose we intend to include both $v$ and its neighbor $w$ in $S$. Each counts as one neighbor of the other. Thus $v$ can help $w$ once $\need(v)-1$ other neighbors can help $v$. We record this by activating the arc $(v,w)$. Vertices with $\need(v)\le1$ can help immediately. If $\need(r)+1$ neighbors can help $r$ by round $t$, then we can choose $r$ as the root. Its neighbors come from round $t$, their neighbors from round $t-1$, and so on back to round 1. Thus every vertex we include is joined to $r$ by a walk of at most $t$ edges in $S$. By \ref{S4}, this cannot happen for $t\le\tau-1$, where $\tau=\lceil1/\eps\rceil$.

Why must such a root appear? After the three discharging rules, the total charge in $Q$ is negative and its absolute value exceeds $4\eps n$, where $n=|V(G)|$. Write $\charge^*(v)$ for the resulting charge at $v$ and keep it fixed. Suppose no root has appeared by round $t$. Thus each $v$ with $\dred(v)\le4$ has at most $\need(v)$ incoming arcs in that round: one more would give a support subgraph rooted at $v$. At each vertex $v$, we compare the number of arcs entering $v$ in round $t$ with the number leaving $v$ in round $t+1$. We will show that if $v$ has negative charge, then the outgoing count exceeds the incoming count by at least $|\charge^*(v)|$. If $v$ has nonnegative charge, then the incoming count can exceed the outgoing count by at most $\charge^*(v)$.

Now we sum over all vertices. Each arc in round $t$ is counted once at its head, and each arc in round $t+1$ is counted once at its tail. Thus the number of active arcs increases by at least $-\sum_{v\in V(Q)}\charge^*(v)>4\eps n$. Only vertices with $\dred(v)\le4$ can help a neighbor, so at most $4n$ arcs can ever become active. Thus a root must appear before $\tau$ such rounds have elapsed.

\paragraph{Discharging rules.}
Give each vertex $v$ initial charge $\charge(v):=4d_G(v)-15$. Since $2|E(G)|\le\mad(G)n<(15/4-\eps)n$, we have
\begin{equation}\label{eq:charge-total}
\sum_{v\in V(G)}\charge(v)=8|E(G)|-15n<-4\eps n.
\end{equation}
Every $4^+$-vertex sends charge by the following 3 rules:
\begin{enumerate}[label=\textup{(R\arabic*)}]
\item\label{R1} $2$ to each very weak $4$-neighbor,
\item\label{R2} $3/2$ to each weak $3$-neighbor, and
\item\label{R3} $1$ to each non-weak $3$-neighbor.
\end{enumerate}

Let $\charge^*(v)$ denote the charge of $v$ after applying \ref{R1}--\ref{R3}.

\begin{lem}[Charge after the rules]\label{lem:six-charges}
Every vertex outside $Q$ has final charge 0. For each $v\in V(Q)$,
\begin{equation}\label{eq:charge-lower}
\charge^*(v)\ge 2d(v)+\dred(v)+d_Q(v)-15.
\end{equation}
Consequently, $\sum_{v\in V(Q)}\charge^*(v)<-4\eps n$.
\end{lem}
\begin{proof}
Every $3$-vertex starts with charge $-3$ and sends nothing. By \ref{S1}, a weak $3$-vertex has two $4^+$-neighbors, each of which sends it $3/2$ by \ref{R2}. A non-weak $3$-vertex has three $4^+$-neighbors, each of which sends it 1 by \ref{R3}. Thus every $3$-vertex finishes with charge 0. A very weak $4$-vertex starts with charge 1 and sends 1 to each of its three non-weak $3$-neighbors. Its fourth neighbor lies in $Q$ by \ref{S3} and sends it 2 by \ref{R1}. Thus its final charge is $1-3+2=0$.

Now fix $v\in V(Q)$. It receives nothing. It sends at most 2 to each of its $d(v)-\dred(v)$ neighbors deleted in forming $G_{\mathrm{red}}$ and exactly 1 to each of its $\dred(v)-d_Q(v)$ non-weak $3$-neighbors. Subtracting these amounts from its initial charge gives
$$
\charge^*(v)\ge4d(v)-15-2\bigl(d(v)-\dred(v)\bigr)-\bigl(\dred(v)-d_Q(v)\bigr)
=2d(v)+\dred(v)+d_Q(v)-15.
$$
The rules preserve total charge, and every vertex outside $Q$ finishes with charge 0. Thus the final assertion follows from \eqref{eq:charge-total}.
\end{proof}

\paragraph{Activating arcs.}
Each edge $vw$ of $Q$ gives two arcs, $(v,w)$ and $(w,v)$. Let $\mathcal{A}_t$ be the set of active arcs in round $t$, starting with $\mathcal{A}_0=\varnothing$. For each $t\ge0$, include $(v,w)$ in $\mathcal{A}_{t+1}$ precisely when $\dred(v)\le4$ and
\begin{equation}\label{eq:active-arcs}
\bigl|\{x\in N_Q(v)\setminus\{w\}:(x,v)\in\mathcal{A}_t\}\bigr|\ge\need(v)-1.
\end{equation}
For example, suppose $\need(v)=2$. If $(x,v)$ is active and $w$ is a neighbor of $v$ other than $x$, then $(v,w)$ is active in the next round: including $w$ allows $v$ to count both $w$ and $x$. This explains the exclusion of $w$ in \eqref{eq:active-arcs}.

We prove by induction on $t$ that $\mathcal{A}_t\subseteq\mathcal{A}_{t+1}$. The base case holds since $\mathcal{A}_0=\varnothing$. For the induction step, suppose $\mathcal{A}_{t-1}\subseteq\mathcal{A}_t$ and take $(v,w)\in\mathcal{A}_t$. Every arc counted in \eqref{eq:active-arcs} to justify $(v,w)$ in round $t$ is still present in $\mathcal{A}_t$ by the induction hypothesis. The same arcs therefore justify $(v,w)$ in round $t+1$. Write $d^-_t(v)$ and $d^+_t(v)$ for the numbers of arcs in $\mathcal{A}_t$ entering and leaving $v$.

\begin{lem}\label{lem:witness}
If $\dred(r)\le4$ and $d^-_t(r)>\need(r)$, then $Q$ contains a support subgraph of radius at most $t$ at $r$.
\end{lem}
\begin{proof}
Include $r$ and choose $\need(r)+1$ arcs entering $r$ in round $t$. For each chosen arc $(v,w)$ in round $s$, include $v$. If $\need(v)\ge2$, then choose $\need(v)-1$ arcs $(x,v)$ from round $s-1$ as in \eqref{eq:active-arcs}. If $\need(v)\le1$, then no further arcs are needed for this choice. This procedure terminates, since the round decreases at each step and no arc is active in round 0.

Let $S$ be the subgraph of $Q$ induced by the vertices we included. The chosen arcs into $r$ give $\need(r)+1$ distinct neighbors of $r$ in $S$. For any other vertex $v$ of $S$, consider one chosen arc $(v,w)$. The vertex $w$ belongs to $S$, as do the $\need(v)-1$ other distinct neighbors chosen when needed. Hence $d_S(v)\ge\need(v)$. Two vertices can count the same neighbor: if both are adjacent to $x$, then including $x$ once supplies a neighbor for each. Every chosen tail has reduced degree at most 4, as does $r$ by hypothesis.

The arcs chosen in round $t$ join neighbors of $r$ to $r$. Those chosen in round $t-1$ join vertices to these neighbors, and so on back to round 1. Thus every vertex we included is joined to $r$ by a walk of at most $t$ edges in $S$. This proves that $S$ is connected and has radius at most $t$ at $r$.
\end{proof}

\begin{cor}\label{cor:indegree-bound}
If $v\in V(Q)$ and $\dred(v)\le4$, then $d^-_t(v)\le\need(v)$ for each $t\in\{0,\ldots,\tau-1\}$.
\end{cor}
\begin{proof}
If more than $\need(v)$ arcs enter $v$, then Lemma~\ref{lem:witness} gives a support subgraph of radius at most $t\le\tau-1$, contrary to \ref{S4}.
\end{proof}

\paragraph{Why the number of active arcs grows.}
We count the active arcs in two consecutive rounds, counting each arc at its head in round $t$ and at its tail in round $t+1$. The following lemma bounds the difference between these counts at each vertex.

\begin{lem}[Charge and active arcs]\label{lem:potential}
For every $v\in V(Q)$ and each $t\in\{0,\ldots,\tau-1\}$, we have
$$
d^+_{t+1}(v)-d^-_t(v)\ge-\charge^*(v).
$$
\end{lem}
\begin{proof}
If $\dred(v)\ge5$, then $v$ sends no arcs. Since $d(v)\ge\dred(v)\ge5$, \eqref{eq:charge-lower} gives $\charge^*(v)\ge d_Q(v)\ge d^-_t(v)$, as required.

Now suppose $\dred(v)\le4$. Let $k_v:=\need(v)$ and let $q:=d_Q(v)$. Recall that $k_v=\dred(v)+q-5$, so $q\ge k_v+1$. Let $i:=d^-_t(v)$ and $o:=d^+_{t+1}(v)$; here $i$ and $o$ are for ``incoming'' and ``outgoing'' arcs. 
We must show that $i-o\le\charge^*(v)$. By Corollary~\ref{cor:indegree-bound}, $i\le k_v$, since one more incoming arc would give a support subgraph rooted at $v$.
\begin{itemize}
\item If $i\le k_v-2$, then $i-o\le k_v-2$, even if no arcs leave $v$.
\item If $i=k_v-1$, then $v$ can help each neighbor $w$ that did not send an arc to $v$: all $k_v-1$ incoming arcs come from neighbors other than $w$. There are $q-i\ge2$ such neighbors. Thus $i-o\le(k_v-1)-2<k_v-2$.
\item If $i=k_v$, then excluding any one neighbor leaves at least $k_v-1$ incoming arcs. Thus all $q$ outgoing arcs are active, so $i-o=k_v-q$.
\end{itemize}

Suppose first that $q\ge2$. In the last case $k_v-q\le k_v-2$, so all three cases give $i-o\le k_v-2$. 
Recall that $k_v=\need(v)=\dred(v)+q-5$. Substituting $k_v+5$ for
$\dred(v)+q$, we have
$$
\charge^*(v)\ge 2d(v)+\dred(v)+q-15
= k_v+2d(v)-10
= k_v-2+2\bigl(d(v)-4\bigr).
$$
Thus $\charge^*(v)\ge k_v-2$, and each unit by which $d(v)$ exceeds 4
improves this lower bound by 2.

Finally, if $q=1$, then $0\le i\le k_v\le q-1=0$, so it suffices to show that $\charge^*(v)\ge0$. Here $\dred(v)=4$, so $v$ has three non-weak $3$-neighbors outside $Q$. Since a $4$-vertex with three such neighbors is very weak, $v\in V(Q)$ implies $d(v)\ge5$. The displayed charge bound now gives $\charge^*(v)\ge0$.

To see how the bound can fail at a root, suppose $d(v)=\dred(v)=4$ and $d_Q(v)=2$. The initial charge of $v$ is 1, and it sends 1 to each of its two non-weak $3$-neighbors, so $\charge^*(v)=-1$. Thus the bound requires at least one more outgoing arc than incoming arcs. Here $\need(v)=1$, and both outgoing arcs are active in round $t+1$. If both neighbors send an arc to $v$ in round $t$, then $v$ has two incoming and two outgoing arcs, so the bound fails. But these two incoming arcs already give a support subgraph rooted at $v$ by Lemma~\ref{lem:witness}.
\end{proof}

\begin{proof}[Finishing the proof of Main Theorem~\ref{thm:six}]
We stop as soon as some vertex $r$ with $\dred(r)\le4$ has more than $\need(r)$ incoming arcs. If this happens in a round $t\le\tau-1$, then Lemma~\ref{lem:witness} gives a support subgraph of radius at most $t$ at $r$, contrary to \ref{S4}. Thus in our supposed counterexample we can continue from each of rounds $0,\ldots,\tau-1$ to the next round.

Sum Lemma~\ref{lem:potential} over $V(Q)$. Each arc active in round $t+1$ is counted once at its tail, and each arc active in round $t$ is counted once at its head. Thus Lemma~\ref{lem:six-charges} gives
$$
|\mathcal{A}_{t+1}|-|\mathcal{A}_t|
\ge-\sum_{v\in V(Q)}\charge^*(v)>4\eps n
\qquad(0\le t\le\tau-1).
$$
Since $\mathcal{A}_0=\varnothing$ and $\tau=\lceil1/\eps\rceil$, summing over these $\tau$ rounds gives $|\mathcal{A}_\tau|>4\eps n\tau\ge4n$. Yet every active arc has a tail $v$ with $d_Q(v)\le\dred(v)\le4$, so there are at most $4n$ possible active arcs. This contradiction proves the theorem.
\end{proof}

\section{Concluding remarks}

Our proofs give explicit bounds on the number of recolorings of each vertex.
For each $\eps\in(0,1)$, the 5-list proof gives
$$
 k_5(\eps)=3\cdot4^{\lceil\log_2((1+\eps)/(2\eps))\rceil}
 <3(1+1/\eps)^2.
$$
For each $\eps\in(0,3/4)$, the 6-list proof gives
$$
 k_6(\eps)=1000\cdot4^{\lceil1/\eps\rceil}
 <4000\cdot4^{1/\eps}.
$$
In the first proof, the radius of the configurations is logarithmic in $1/\eps$.
In the second, the active-arc argument gives a radius linear in $1/\eps$.
Since our extension bound is exponential in the radius, these give different dependences on $\eps$.
It would be interesting to obtain a polynomial bound in the 6-list setting.
It would also be interesting to increase the density threshold $15/4$ toward $4$, as suggested by the Mad Coloring Reconfiguration Conjecture.

\section*{Statement on AI Use}
The main proof ideas originated with the authors. But we used AI (Claude Opus 5.5 and
ChatGPT Astra 6.2) to help manage some of the details, particularly finding the discharging argument in
Section~\ref{sec:six-discharging} and drawing the figures.

\footnotesize{

}

\end{document}